\documentclass[11pt]{article}
\usepackage[letterpaper,margin=1in]{geometry}
\usepackage[numbers,sort&compress]{natbib}
\newcommand{\R}{\mathbb{R}}
\newcommand{\dom}{\operatorname{dom}}
\usepackage{amsmath,amssymb,amsthm,mathtools}
\newtheorem{algorithm}{Algorithm}
\usepackage{booktabs,multirow,graphicx,xcolor,tabularx,array}
\usepackage[hidelinks]{hyperref}\usepackage{url}

\newtheorem{theorem}{Theorem}
\newtheorem{proposition}{Proposition}
\newtheorem{corollary}[theorem]{Corollary}
\newtheorem{lemma}[theorem]{Lemma}
\theoremstyle{definition}
\newtheorem{assumption}{Assumption}
\newtheorem{property}{Property}
\newtheorem{definition}{Definition}
\newtheorem{remark}{Remark}

\newcommand{\N}{\mathbb{N}}
\newcommand{\Pp}{\mathbb{P}}
\newcommand{\Ee}{\mathbb{E}}
\newcommand{\F}{\mathcal{F}}

\newcommand{\cE}{\mathcal{E}}
\newcommand{\cT}{\mathcal{T}}
\newcommand{\cX}{\mathcal{X}}
\newcommand{\crit}{\operatorname{crit}}
\newcommand{\dist}{\operatorname{dist}}

\newcommand{\limsupk}{\limsup_{k\to\infty}}
\allowdisplaybreaks[2]
\title{Randomized Block and Parallel Proximal Linearization without Mandatory Sweeps}

\author{Weifeng Yang}
\date{}
\begin{document}
\maketitle

\begin{abstract}
Proximal alternating linearized minimization (PALM) and its extensions establish whole-sequence convergence for nonconvex nonsmooth block problems only under bounded sweep windows. In multilinear factorizations, mandatory sweeps interrupt bursts reusing cached factor products, force updates on converged blocks, and restrict parallel subset sampling. We break this barrier for composite block problems across single-block draws, unbounded bursts, joint-majorized parallel subsets, history dependence, and exact or stochastic gradients. Under selected-block decrease, all virtual block residuals vanish if and only if, for each block and positive tolerance, its residual exceeds that tolerance only finitely often or the block is selected infinitely often while its residual exceeds that tolerance. Crucially, we establish---to our knowledge, for the first time in nonconvex nonsmooth block optimization with extended-real-valued constraints---almost-sure finite trajectory length without mandatory sweeps, isolated cluster points, or deterministic limiting values, by applying the Kurdyka--{\L}ojasiewicz inequality at the virtual full proximal point, telescoping a regularized desingularizer of the objective gap, and transferring summability via a conditional Borel--Cantelli lemma. An augmented potential covers memory-based estimators, yielding almost-sure and almost-uniform whole-sequence convergence to a measurable critical limit, strong $L^p$ and $p$-Wasserstein convergence ($1\leq p<\infty$) on a common compact set, and almost-uniform rates under tail moment decay. Across 1,920 paired runs of 16 methods on four $\ell_0$-sparse nonnegative matrix and tensor benchmarks, sweep-free schedules attain the lowest mean objectives on all datasets. 
\end{abstract}

\section{Introduction}
\label{sec:intro}

We consider the nonconvex and nonsmooth block optimization problem
\begin{equation}
\label{eq:problem}
 \min_{X=(x_1,\ldots,x_N)}
 J(X):=H(x_1,\ldots,x_N)+\sum_{i=1}^{N}F_i(x_i),
\end{equation}
where $H$ is a continuously differentiable coupling function and each $F_i$ is a proper lower semicontinuous function encoding nonsmooth penalties or hard constraints such as nonnegativity and $\ell_0$ cardinality bounds. The problem in Eq. (\ref{eq:problem}) covers, for example, sparse nonnegative matrix factorization~\citep{yang2026ijcnn,peharz2012sparse}, nonnegative tensor decomposition~\citep{wang2025monotone,durand2024missing}, matrix completion~\citep{xu2012completion,yahaya2019random}, and dictionary learning~\citep{aharon2006ksvd,mairal2009online}. Updating a single block $x_i$ or a subset of blocks $S_k\subseteq[N]$ exploits a much simpler local majorant of $H$ than a full-variable step. More importantly, in multilinear factorizations, holding the unselected blocks fixed allows consecutive updates of an active block or subset to reuse expensive intermediate contractions: in $\ell_0$-constrained sparse nonnegative matrix factorization ($\ell_0$-SNMF, $M\approx UV$), repeated updates of $U$ reuse the cached products $VV^{\mathsf T}$ and $MV^{\mathsf T}$, while in $\ell_0$-constrained sparse nonnegative canonical polyadic tensor factorization ($\ell_0$-SNCP), repeated updates of mode $A_i$ reuse the Gram matrices and matricized-tensor Khatri--Rao products determined by the remaining modes.

For deterministic cyclic updates, PALM linearizes $H$ with respect to the active block and applies the proximal mapping of $F_i$~\citep{bolte2014palm}. Following \citet{attouch2013convergence}, its whole-sequence convergence proof combines sufficient decrease, a relative subgradient bound, and the K{\L} inequality to establish finite trajectory length. Inertial, Bregman, and block-majorization methods preserve this proof structure under cyclic or bounded-window orders~\citep{pock2016ipalm,hien2020ibpg,ahookhosh2021bpalm,hien2023titan}, deterministic block linearization unifies Jacobi and Gauss--Seidel updates~\citep{huang2025deepbplm}, and ABPL$^+$ permits a random block permutation within each cycle~\citep{yang2023abpl}. IBPL$^+$-TP~\citep{yang2026ibpltp} and GGBPL~\citep{yang2026ggbpl} use cyclic block updates and focus on two-phase adaptive momentum and the geometry of the proximal step, respectively. Stochastic extensions further incorporate variance-reduced gradient estimators~\citep{driggs2020spring,hertrich2022ispalm}, finite-sum sample reshuffling~\citep{qiu2025normprr}, or increasing mini-batches on a single composite variable~\citep{atenas2026pss}. Across all these multi-block K{\L} analyses, however, block selection remains enclosed in a mandatory sweep: every block must be updated at least once within a uniformly bounded window of iterations, such as each cycle of $N$ updates in PALM and ABPL$^+$ or within each bounded outer loop in the repeated-block rule of IBPG~\citep{hien2020ibpg}. Although a bounded sweep window immediately controls the full subgradient of $J$ via recent step lengths, it forces the algorithm to interrupt a productive burst and recompute cross-block products on an artificial schedule.

Moreover, dropping mandatory sweeps invalidates the trailing-window subgradient bound, and existing randomized block analyses recover convergence only under weaker stationarity notions or structural assumptions that exclude or need not hold on $\ell_0$-constrained factorizations. Asynchronous randomized PALM~\citep{davis2016sapalm} establishes convergence rates for an expected stationarity measure rather than almost-sure whole-sequence convergence. Recently, \citet{perez2025randomized} related virtual full proximal steps to randomized single-block updates for Eq. (\ref{eq:problem}) and proved almost-sure cluster-point stationarity, yet their whole-sequence convergence theorem requires at least one isolated cluster point and does not cover synchronous parallel subsets. \citet{yang2026error} proved almost-sure whole-sequence convergence for randomized block methods under error-bound and K{\L} conditions, but their block theorem assumes a finite-valued objective with locally Lipschitz continuous gradients, excluding extended-real-valued indicators of nonconvex $\ell_0$ sparsity sets. \citet{zhang2026inexact} analyzed Riemannian variance-reduced updates with convex nonsmooth regularizers alongside an abstract stochastic K{\L} theorem; however, her sequential convergence clause requires the limiting objective value to equal a single deterministic constant almost surely, whereas in nonconvex sparse factorizations even the first random block choice from a fixed initial point can steer the iterates with positive probability toward critical basins with distinct objective values.

Therefore, we remove the mandatory-sweep restriction and establish whole-sequence K{\L} convergence for general randomized block and parallel proximal-linearization schedules---spanning single-block draws, unbounded geometric bursts, joint-majorized synchronous parallel subsets, and history-dependent rules---without requiring isolated cluster points or deterministic limiting objective values. Dropping bounded sweep windows breaks two pillars of the classical PALM proof: zero displacement on an unselected block $i\notin S_k$ does not imply stationarity of block $i$, and arbitrarily long activation gaps prevent trailing sums of step lengths $\|X^{k+1}-X^k\|$ from bounding $\dist(0,\partial J(X^k))$ at every step. First, by tracking the virtual proximal residual $R_i^k$ of every block, we prove that under selected-block decrease, $R_i^k\to 0$ for all $i\in[N]$ is characterized sharply by an explicit pathwise finite-or-recurrent event $\Omega_{\mathrm{FR}}$. Second, and centrally, Theorem~\ref{thm:exact} resolves the unbounded-gap K{\L} bottleneck for exact partial gradients: whenever the sampled subset $S_k$ has a uniformly positive conditional probability of capturing a fixed fraction of the total virtual model decrease, evaluating the K{\L} inequality directly at the virtual full proximal point $Z^k$ via the regularized desingularizer $\psi(r)=2\varphi(\frac{r}{2})+\sqrt{r}$ and transferring summability through a conditional Borel--Cantelli lemma (Lemma~\ref{lem:weighted}) guarantees finite trajectory length almost surely. Crucially, because the K{\L} telescoping bound is executed pathwise while summability is transferred solely on pre-sampling model gains, trajectories initialized at the same point are free to settle into critical basins with genuinely different objective values. Updates carrying gradient-estimator memory are incorporated via an augmented K{\L} potential (Theorem~\ref{thm:finite-length}), and measure-theoretic arguments elevate pathwise Cauchy convergence to whole-sequence almost-uniform, strong $L^p$, and Wasserstein convergence (Theorem~\ref{thm:global}).

\subsection{Contributions}
Our main contributions are as follows. 
\begin{itemize}
 \item \textbf{Breaking mandatory sweeps across single-block, unbounded-burst, and parallel updates.} We formulate a general sweep-free randomized proximal-linearization algorithm (Algorithm~\ref{alg:framework}) uniting single-block draws, arbitrarily long bursts, joint-majorized synchronous parallel subsets, exact or stochastic gradient estimators, and history-dependent rules, establishing a sharp structural taxonomy that separates unbounded-horizon schedules from classical sweep-bound methods (Table~\ref{tab:schedules}).
 \item \textbf{First sweep-free K{\L} finite-length theory without isolated limits or deterministic terminal values.} Anchored by our exact pathwise finite-or-recurrent characterization of full virtual residual convergence (Proposition~\ref{prop:fr-iff}) within a four-step proof architecture (Property~\ref{prop:roadmap}), we prove almost-sure finite trajectory length for exact-gradient randomized single-block, sticky-burst, and parallel-subset updates on nonconvex nonsmooth problems without isolated cluster points, global gradient smoothness, or deterministic limiting objective values (Theorem~\ref{thm:exact}), alongside an augmented K{\L} potential theorem covering estimator memory and active-set parallel rules (Theorem~\ref{thm:finite-length}).
 \item \textbf{Strong whole-sequence stochastic convergence hierarchy and quantitative tail rates.} Moving beyond standard subsequence or pointwise statements, we prove whole-sequence almost-sure and almost-uniform convergence to a measurable critical random variable, establish strong $L^p$ and $p$-Wasserstein convergence of all finite orders $1\leq p<\infty$ on a common deterministic compact set, and derive explicit quantitative almost-uniform convergence rates under tail moment decay (Theorem~\ref{thm:global}, Corollary~\ref{cor:hierarchy}, and Corollary~\ref{cor:au-rate}).
 \item \textbf{Consistent empirical gains and mechanism validation in sparse matrix and tensor factorizations.} Across 1,920 paired runs of 16 methods on four $\ell_0$-SNMF and $\ell_0$-SNCP benchmarks, our sweep-free schedules achieve the lowest mean objective on every dataset---improving upon the leading external baselines by $4.95\%$ ($30/30$ wins) and $2.84\%$ on matrices and by $8.27\%$ and $18.33\%$ on tensors---while 160 matched-stepsize ablation runs and 1,024-step activation tracking quantify multi-mode parallel overhead and demonstrate monotone convergence across single-factor waits of up to $35$ consecutive updates.
\end{itemize}

\section{Preliminaries}
\label{sec:prelim}

Let $(\Omega,\F,\Pp)$ be a probability space, $\N:=\{1,2,\ldots\}$, and $[N]:=\{1,\ldots,N\}$. We use the Euclidean product norm unless a positive-definite metric $\|u\|_D:=\sqrt{\langle u,Du\rangle}$ is displayed explicitly. For events $\{B_k\}$, $\limsup_k B_k:=\bigcap_{K=0}^{\infty}\bigcup_{k=K}^{\infty}B_k$ denotes the event that $B_k$ occurs infinitely often. For a set $C\subseteq\R^n$, $\dist(x,C):=\inf_{z\in C}\|x-z\|$.

For a proper lower semicontinuous function $f:\R^n\to(-\infty,+\infty]$ with domain $\dom f:=\{x\in\R^n:f(x)<\infty\}$, the Fr\'{e}chet subdifferential at $x\in\dom f$ is
\begin{equation}
\label{eq:frechet-subdiff}
 \widehat\partial f(x):=
 \left\{v\in\R^n:\liminf_{y\to x,\,y\neq x}
 \frac{f(y)-f(x)-\langle v,y-x\rangle}{\|y-x\|}\geq0\right\},
\end{equation}
and the limiting subdifferential is
\begin{equation}
\label{eq:limiting-subdiff}
 \partial f(x):=\left\{v\in\R^n:\exists x^j\to x,\ f(x^j)\to f(x),\
 v^j\to v\text{ with }v^j\in\widehat\partial f(x^j)\right\}.
\end{equation}
By Eq. (\ref{eq:limiting-subdiff}), if $x^j\to x$, $f(x^j)\to f(x)$, $v^j\in\partial f(x^j)$, and $v^j\to v$, then $v\in\partial f(x)$ (graph closedness along function-convergent sequences). We denote the critical set of $J$ by $\crit J:=\{X:0\in\partial J(X)\}$.

\begin{definition}[Kurdyka--{\L}ojasiewicz property]
\label{def:kl}
A proper lower semicontinuous function $f:\R^n\to(-\infty,+\infty]$ has the K{\L} property at $\bar x\in\dom\partial f$ if there exist $\eta>0$, a neighborhood $U$ of $\bar x$, and a continuous concave desingularizing function $\varphi:[0,\eta)\to\R_+$ such that $\varphi(0)=0$, $\varphi$ is continuously differentiable on $(0,\eta)$, $\varphi'(s)>0$ for every $s\in(0,\eta)$, and
\begin{equation}
\label{eq:kl-def}
 \varphi'\bigl(f(x)-f(\bar x)\bigr)\dist(0,\partial f(x))\geq1
\end{equation}
whenever $x\in U$ and $f(\bar x)<f(x)<f(\bar x)+\eta$. We call $f$ a K{\L} function if Eq. (\ref{eq:kl-def}) holds at every point of $\dom\partial f$.
\end{definition}

\begin{definition}[Almost-uniform and Wasserstein convergence]
\label{def:au-wasserstein}
Measurable random vectors $X^k:\Omega\to\R^n$ converge almost uniformly to $X^\star:\Omega\to\R^n$ if, for every $\delta>0$, there exists $E_\delta\in\F$ with $\Pp(E_\delta)<\delta$ such that
\begin{equation}
\label{eq:au-def}
 \sup_{\omega\in\Omega\setminus E_\delta}
 \|X^k(\omega)-X^\star(\omega)\|\to0
 \qquad\text{as }k\to\infty.
\end{equation}
For probability laws $\mu$ and $\nu$ on $\R^n$ with finite $p$th moments ($1\leq p<\infty$), their $p$-Wasserstein distance is
\begin{equation}
\label{eq:wasserstein-def}
 W_p(\mu,\nu):=
 \left(\inf_{\pi\in\Pi(\mu,\nu)}
 \int_{\R^n\times\R^n}\|x-y\|^p\,d\pi(x,y)\right)^{\frac{1}{p}},
\end{equation}
where $\Pi(\mu,\nu)$ is the set of all couplings of $\mu$ and $\nu$.
\end{definition}

We also record measurable selection and pointwise limit facts used throughout the stochastic analysis. Let $\{\F_k\}_{k\geq0}$ be a filtration on $(\Omega,\F,\Pp)$. When a local proximal model depends on $\F_k$-measurable parameters and a fixed proper lower semicontinuous function $F_i$, and its solution set is nonempty and closed, a measurable nearest minimizer is constructed as follows: for each closed rational ball $B$, the restricted infimum of the model on $B$ is lower semicontinuous in its finite-dimensional parameters by compactness, while the unrestricted infimum equals the countable infimum over such rational balls and is therefore Borel. Because the solution set meets $B$ precisely when these two infima coincide, taking countable unions over rational balls inside any open set establishes measurability of the closed-valued solution map, and joint measurability of distance yields measurability of the minimal distance to the current block $x_i^k$. Intersecting the solution set with the closed ball of this minimal radius centered at $x_i^k$ yields a Borel graph with nonempty compact sections; applying the Borel measurable selection theorem and composing with the $\F_k$-measurable parameters produces an $\F_k$-measurable nearest minimizer. For Euclidean $\ell_0$ sparse nonnegative projections, breaking ties by a fixed coordinate order yields an explicit Borel selection.

\begin{lemma}[Measurable pointwise limit]
\label{lem:measurable-limit}
If $X^k:\Omega\to\R^n$ is measurable for every $k\geq0$ and $\{X^k(\omega)\}$ converges on a measurable event $C\in\F$ with $\Pp(C)=1$, then there exists a measurable random variable $X^\star:\Omega\to\R^n$ such that $X^\star(\omega)=\lim_{k\to\infty}X^k(\omega)$ for every $\omega\in C$.
\end{lemma}

\begin{proof}
Define $X^\star(\omega):=\lim_{k\to\infty}X^k(\omega)$ on $C$ and $X^\star(\omega):=0$ on $C^c$. Each coordinate of $X^\star$ is the pointwise limit of measurable real-valued functions on $C\in\F$ and identically zero on $C^c\in\F$, so $X^\star$ is $\F$-measurable.
\end{proof}

\section{Randomized Block and Parallel Proximal Linearization}
\label{sec:framework}

At iteration $k$, a gradient estimator defines $G_i^k$ and a positive-definite metric $D_i^k$ for every block $i\in[N]$, after which a selection rule draws a nonempty subset $S_k\subseteq[N]$. Only the quantities associated with $i\in S_k$ need to be evaluated unless an adaptive selection rule requires additional block quantities. For each $i\in S_k$, the update is
\begin{equation}
\label{eq:update}
x_i^{k+1}\in\arg\min_u\left\{
 F_i(u)+\langle G_i^k,u-x_i^k\rangle
 +\frac{1}{2}\|u-x_i^k\|_{D_i^k}^2\right\},
\qquad
x_i^{k+1}=x_i^k\quad(i\notin S_k).
\end{equation}
A singleton $S_k$ produces a single-block update, consecutive identical choices produce a burst, and a multi-element subset produces a synchronous parallel update. The gradient estimate $G_i^k$ can be exact, stochastic, or variance reduced, and the selection law of $S_k$ may depend on the filtration $\F_k$ generated by past iterates, selected subsets, and estimator states (with $S_k$ measurable with respect to $\F_{k+1}$).

For every block $i\in[N]$, including unselected blocks, we define the virtual proximal set and virtual block residual
\begin{equation}
\label{eq:virtual-prox}
\cT_i^k(X^k):=\arg\min_u\left\{
F_i(u)+\langle G_i^k,u-x_i^k\rangle
+\frac{1}{2}\|u-x_i^k\|_{D_i^k}^2\right\},
\qquad
R_i^k:=\dist\bigl(x_i^k,\cT_i^k(X^k)\bigr).
\end{equation}
The virtual proximal set in Eq. (\ref{eq:virtual-prox}) is an analytical device and need not be computed for $i\notin S_k$ unless required by an adaptive selection rule. Measuring $R_i^k$ avoids equating the zero displacement of an inactive block with local stationarity; indeed, $R_i^k=0$ characterizes optimality of $x_i^k$ for the current block model and implies $0\in\partial_i J(X^k)$ when $G_i^k=\nabla_i H(X^k)$.

Let $d_i^k:=x_i^{k+1}-x_i^k$, $d^k:=X^{k+1}-X^k$, and let $d_{S_k}^k$ collect the increments on $S_k$ (extended by zeros outside $S_k$ when added to $X^k$). For synchronous updates over $S_k$, we require a joint majorant $M_{S_k}^k$ and block-diagonal metric $D_{S_k}^k:=\mathrm{diag}(D_i^k)_{i\in S_k}$ satisfying
\begin{equation}
\label{eq:supp-majorant}
 H(X^k+d_{S_k}^k)\leq H(X^k)
 +\langle\nabla_{S_k}H(X^k),d_{S_k}^k\rangle
 +\frac{1}{2}\|d_{S_k}^k\|_{M_{S_k}^k}^2
\end{equation}
and the uniform metric surplus condition
\begin{equation}
\label{eq:supp-surplus}
 D_{S_k}^k-M_{S_k}^k\succeq 2aI
\end{equation}
for some constant $a>0$. Separate coordinate Lipschitz constants yield Eq. (\ref{eq:supp-majorant}) when $|S_k|=1$, whereas simultaneous multi-block updates require a joint majorant controlling cross-block coupling over $S_k$.

\begin{assumption}[Basic analytic conditions]
\label{ass:basic}
Let $X^0\in\dom J$ and let $\{\varepsilon_k\}$ be a nonnegative sequence with $\sum_{k=0}^{\infty}\varepsilon_k<\infty$. For each trajectory, the corrected working set $\{X:J(X)\leq J(X^0)+\sum_{k=0}^{\infty}\varepsilon_k\}$ is compact, $H$ has locally Lipschitz partial gradients on an open neighborhood of this set, every $F_i$ is proper and lower semicontinuous, the proximal subproblems in Eq. (\ref{eq:update}) and Eq. (\ref{eq:virtual-prox}) have nonempty solution sets, $J$ is continuous on its domain in a neighborhood of the working set, and $J$ is a K{\L} function. The metrics satisfy $\|D_i^k\|\leq\overline d$ for a uniform constant $\overline d<\infty$ and satisfy Eq. (\ref{eq:supp-majorant}) and Eq. (\ref{eq:supp-surplus}) on each admissible selected subset $S_k$. The gradient errors are $e_i^k:=G_i^k-\nabla_iH(X^k)$. The iterates and virtual selections are measurable and adapted, and $\crit J$ is Borel. For the Euclidean $\ell_0$ sparse nonnegative projection, we retain the largest positive entries up to the prescribed cardinality and break ties by increasing index; when a nearest minimizer to $x_i^k$ is required, we first maximize its inner product with $x_i^k$ among tied projections of equal norm and then break remaining ties by increasing index, which defines a Borel selection.
\end{assumption}

\begin{algorithm}[Randomized block and parallel proximal linearization]
\label{alg:framework}
\normalfont Initialize $X^0\in\dom J$, the gradient-estimator state, and the selection state. For $k=0,1,\ldots$, execute:
\begin{enumerate}
\item Specify the gradient estimator, metric, and subset selection law, including deterministic tie-breaking rules. Evaluate any quantities needed to select the subset.
\item Sample a nonempty subset $S_k\subseteq[N]$ given $\F_k$ and evaluate any remaining $G_i^k$ and $D_i^k$ for $i\in S_k$.
\item Update $x_i^{k+1}$ for $i\in S_k$ via Eq. (\ref{eq:update}) and set $x_i^{k+1}=x_i^k$ for $i\notin S_k$.
\item Update the gradient-estimator memory and selection state.
\end{enumerate}
\end{algorithm}

Table~\ref{tab:schedules} classifies representative update rules according to whether they enforce a mandatory sweep window, allow consecutive repetitions on the same block, update parallel subsets synchronously, use stochastic gradient estimators, or depend on past history, and records which finite-length theorem certifies each sweep-free family.

\begin{table*}[t]
\caption{Comparison of block update schedules. Sweep indicates a deterministic finite window covering all blocks, Repeat indicates that consecutive selections may coincide, Oracle indicates stochastic gradient estimation, and History indicates dependence on past selections, stale reads, or estimator states.}
\label{tab:schedules}
\centering
\scriptsize
\setlength{\tabcolsep}{2pt}
\begin{tabularx}{\textwidth}{@{}>{\raggedright\arraybackslash}p{0.21\textwidth}*{5}{>{\centering\arraybackslash}p{0.075\textwidth}}>{\raggedright\arraybackslash}X@{}}
\toprule
Schedule family & Sweep & Repeat & Parallel & Oracle & History & Relationship and finite-length guarantee \\
\midrule
PALM and cyclic BPL & yes & no & no & no & no & deterministic cyclic sweep \\
ABPL$^+$ and random reshuffling & yes & yes & no & no & yes & random permutation with repetitions only across sweeps \\
IBPG repeated-block rule & yes & yes & no & no & yes & repetition inside a bounded sweep \\
SAPALM & no & yes & async. & yes & yes & i.i.d. block draws with stale reads \\
SPRING with SARAH & yes (two blocks) & no & no & yes (VR) & yes & alternating variance-reduced sweep \\
iSPALM and TITAN & yes & varies & no & varies & yes & inertial block majorization \\
\midrule
Random Block & no & yes & no & no & no & Theorem~\ref{thm:exact}, positive sampling probabilities \\
Random Subset & no & yes & optional & no & optional & Theorem~\ref{thm:exact}, under Eq. (\ref{eq:mass}) \\
Random Burst Block & no & yes & no & no & yes & Theorem~\ref{thm:exact}, sticky Markov chain \\
Random Parallel & no & yes & yes & no & optional & Theorem~\ref{thm:exact}, Eq. (\ref{eq:supp-majorant}), Eq. (\ref{eq:supp-surplus}), and Eq. (\ref{eq:mass}) \\
Stochastic Random Block or Parallel & no & yes & optional & yes & yes & Theorem~\ref{thm:finite-length}, under Assumption~\ref{ass:kernel} \\
Sample-Reuse Stochastic Burst & no & yes & no & yes & yes & Theorem~\ref{thm:finite-length}, under Assumption~\ref{ass:kernel} and Eq. (\ref{eq:sample-reuse-err}) \\
Adaptive Burst and Parallel & no & yes & optional & optional & yes & For exact gradients, Theorem~\ref{thm:exact} under Eq. (\ref{eq:mass}); Theorem~\ref{thm:finite-length} for active-set rule \\
\bottomrule
\end{tabularx}
\end{table*}

The distinction between bounded-window repetition and Random Burst Block in Table~\ref{tab:schedules} is concrete: IBPG repeats a block only inside an outer cycle of uniformly bounded length that touches every block, whereas Random Burst Block draws or adapts the burst duration without any deterministic coverage bound. Sample-Reuse Stochastic Burst reuses one mini-batch across consecutive local updates of the active block, whose accumulated bias is controlled by a summable batch-error condition in Section~\ref{subsec:schedules}.

\section{Convergence Analysis and Main Results}
\label{sec:convergence}

We organize the convergence analysis into four sequential steps that parallel deterministic PALM while directly resolving unselected blocks, unbounded activation gaps, and stochastic trajectory limits.

\begin{property}[Four-step convergence structure]
\label{prop:roadmap}
The convergence proof consists of four sequential steps:
\begin{enumerate}
 \item Prove sufficient decrease on the selected block subset $S_k$ and square summability of the selected virtual block residuals (Theorem~\ref{thm:descent}).
 \item Prove that the pathwise finite-or-recurrent event $\Omega_{\mathrm{FR}}$ is necessary and sufficient for all virtual block residuals to vanish under selected-block decrease. When $e^k\to0$, this yields a vanishing subgradient at the virtual full proximal point $Z^k$ and compactness and connectedness of the cluster set (Proposition~\ref{prop:fr-iff} and Theorem~\ref{thm:cluster}).
 \item Prove finite trajectory length via the K{\L} property either directly at $Z^k$ for exact-gradient randomized schedules satisfying a conditional progress bound (Theorem~\ref{thm:exact}) or at an augmented state $Y^k$ for updates carrying estimator memory (Theorem~\ref{thm:finite-length}).
 \item Establish whole-sequence convergence to a measurable critical random limit almost surely and almost uniformly, together with quantitative tail rates under tail moment decay and strong $L^p$ and $p$-Wasserstein convergence on a common deterministic compact set (Theorem~\ref{thm:global}, Corollary~\ref{cor:hierarchy}, and Corollary~\ref{cor:au-rate}).
\end{enumerate}
\end{property}

\subsection{Selected-block decrease and finite-or-recurrent residual characterization}
\label{subsec:descent-fr}

We begin with sufficient decrease for synchronous subset updates under summable gradient-error perturbations.

\begin{theorem}[Selected-block decrease]
\label{thm:descent}
Suppose Assumption~\ref{ass:basic} holds, including Eq. (\ref{eq:supp-majorant}) and Eq. (\ref{eq:supp-surplus}), and let $\{\varepsilon_k\}$ be a nonnegative pathwise sequence with $\sum_{k=0}^{\infty}\varepsilon_k<\infty$ such that
\begin{equation}
\label{eq:error-pairing}
 -\langle e_{S_k}^k,d_{S_k}^k\rangle\leq \frac{a}{2}\|d^k\|^2+\varepsilon_k,
 \qquad e_{S_k}^k:=G_{S_k}^k-\nabla_{S_k}H(X^k).
\end{equation}
Then
\begin{equation}
\label{eq:descent}
 J(X^{k+1})\leq J(X^k)-\frac{a}{2}\|d^k\|^2+\varepsilon_k,
 \qquad
 \sum_{k=0}^{\infty}\|d^k\|^2<\infty,
 \qquad
 \sum_{k=0}^{\infty}\sum_{i\in S_k}(R_i^k)^2<\infty.
\end{equation}
Consequently, $\Phi_k:=J(X^k)+\sum_{t=k}^{\infty}\varepsilon_t$ is nonincreasing and convergent, and $d^k\to0$.
\end{theorem}

\begin{proof}
Comparing the selected proximal update $x_i^{k+1}$ in Eq. (\ref{eq:update}) against $u=x_i^k$ for each $i\in S_k$ and summing over $i\in S_k$ gives
\begin{equation}
\label{eq:prox-opt-sum}
 \sum_{i\in S_k}\left[F_i(x_i^{k+1})-F_i(x_i^k)
 +\langle G_i^k,d_i^k\rangle
 +\frac{1}{2}\|d_i^k\|_{D_i^k}^2\right]\leq0.
\end{equation}
Adding Eq. (\ref{eq:supp-majorant}) to Eq. (\ref{eq:prox-opt-sum}) and applying Eq. (\ref{eq:supp-surplus}) yields
\begin{equation}
\label{eq:raw-drop}
 J(X^{k+1})-J(X^k)
 \leq -a\|d^k\|^2-\langle e_{S_k}^k,d_{S_k}^k\rangle.
\end{equation}
Combining Eq. (\ref{eq:raw-drop}) with Eq. (\ref{eq:error-pairing}) gives the first inequality in Eq. (\ref{eq:descent}) (in particular, Young's inequality satisfies Eq. (\ref{eq:error-pairing}) with $\varepsilon_k=\frac{1}{2a}\|e_{S_k}^k\|^2$). Defining $\Phi_k:=J(X^k)+\sum_{t=k}^{\infty}\varepsilon_t$, we have $\Phi_{k+1}+\frac{a}{2}\|d^k\|^2\leq\Phi_k$, so $\{X^k\}$ remains in the compact working set of Assumption~\ref{ass:basic} and $\{\Phi_k\}$ is bounded below by lower semicontinuity of $J$. Summing from $k=0$ to $\infty$ yields $\sum_{k=0}^{\infty}\|d^k\|^2<\infty$ and $d^k\to0$. Finally, for every $i\in S_k$, $x_i^{k+1}\in\cT_i^k(X^k)$ implies $R_i^k\leq\|d_i^k\|$, which proves $\sum_{k=0}^{\infty}\sum_{i\in S_k}(R_i^k)^2<\infty$.
\end{proof}

To relate selected-block residual summability in Eq. (\ref{eq:descent}) to unselected blocks, define for each $i\in[N]$ and $m\in\N$ the unresolved-residual and activation events
\begin{equation}
\label{eq:events}
 U_{i,m}^k:=\{R_i^k>\frac{1}{m}\},
 \qquad A_i^k:=\{i\in S_k\},
\end{equation}
and the pathwise finite-or-recurrent event
\begin{equation}
\label{eq:fr}
\Omega_{\mathrm{FR}}
:=\bigcap_{i=1}^{N}\bigcap_{m=1}^{\infty}
\left[
 \left(\limsupk U_{i,m}^k\right)^c
 \cup
 \limsupk\left(U_{i,m}^k\cap A_i^k\right)
\right].
\end{equation}

\begin{lemma}[Measurability and hitting-time representation of $\Omega_{\mathrm{FR}}$]
\label{lem:fr-measurable}
If $R_i^k$ and $\boldsymbol{1}_{\{i\in S_k\}}$ are measurable for all $i\in[N]$ and $k\geq0$, then $\Omega_{\mathrm{FR}}\in\F$. Moreover, for fixed $i$ and $m$, on the event where $\Gamma_{i,m}(\omega):=\{k:\omega\in U_{i,m}^k\cap A_i^k\}$ is infinite, there exists a unique strictly increasing enumeration $n\mapsto\tau_{i,m}(n,\omega)$ from $\N$ onto $\Gamma_{i,m}(\omega)$; if $U_{i,m}^k\in\F_k$ and $A_i^k\in\F_{k+1}$, then $\tau_{i,m}(1):=\inf\{k\geq0:U_{i,m}^k\cap A_i^k\text{ occurs}\}$ and $\tau_{i,m}(n+1):=\inf\{k>\tau_{i,m}(n):U_{i,m}^k\cap A_i^k\text{ occurs}\}$ (with $\inf\varnothing=+\infty$) define $\{\F_k\}$-stopping times $\tau_{i,m}(n)+1$.
\end{lemma}

\begin{proof}
Each $U_{i,m}^k$ and $A_i^k$ in Eq. (\ref{eq:events}) belongs to $\F$, and Eq. (\ref{eq:fr}) uses only countable unions, countable intersections, and complements, so $\Omega_{\mathrm{FR}}\in\F$. Every infinite subset of $\{0,1,\ldots\}$ admits a unique order-preserving bijection from $\N$ via recursive minimization. Furthermore, $\{\tau_{i,m}(1)+1\leq k\}=\bigcup_{j=0}^{k-1}(U_{i,m}^j\cap A_i^j)\in\F_k$, and induction over $n$ yields $\{\tau_{i,m}(n)+1\leq k\}\in\F_k$ for all $n\in\N$.
\end{proof}

\begin{proposition}[Finite-or-recurrent residual characterization]
\label{prop:fr-iff}
On every trajectory satisfying $\sum_{k=0}^{\infty}\sum_{i\in S_k}(R_i^k)^2<\infty$ in Eq. (\ref{eq:descent}),
\begin{equation}
\label{eq:fr-iff}
 \omega\in\Omega_{\mathrm{FR}}
 \quad\Longleftrightarrow\quad
 R_i^k(\omega)\to0\ \text{for every }i\in[N].
\end{equation}
Thus, $\Pp(\Omega_{\mathrm{FR}})=1$ is necessary and sufficient for almost-sure vanishing of all virtual block residuals under Eq. (\ref{eq:descent}).
\end{proposition}

\begin{proof}
Suppose $\omega\in\Omega_{\mathrm{FR}}$ and fix $i\in[N]$. If $R_i^k(\omega)\not\to0$, there exists $m\in\N$ such that $U_{i,m}^k$ occurs infinitely often at $\omega$. Then $(\limsup_k U_{i,m}^k)^c$ fails, so Eq. (\ref{eq:fr}) forces $U_{i,m}^k\cap A_i^k$ to occur infinitely often at $\omega$. Consequently,
\begin{equation}
\label{eq:fr-contradiction}
 \sum_{k=0}^{\infty}\sum_{j\in S_k}(R_j^k(\omega))^2
 \geq\sum_{k:\,\omega\in U_{i,m}^k\cap A_i^k}(R_i^k(\omega))^2
 \geq\sum_{k:\,\omega\in U_{i,m}^k\cap A_i^k}\frac{1}{m^2}=+\infty,
\end{equation}
contradicting $\sum_{k=0}^{\infty}\sum_{j\in S_k}(R_j^k(\omega))^2<\infty$. Hence $R_i^k(\omega)\to0$ for every $i\in[N]$. Conversely, if $R_i^k(\omega)\to0$ for all $i\in[N]$, then for every $i$ and $m$, $U_{i,m}^k$ occurs only finitely often, so $\omega\in(\limsup_k U_{i,m}^k)^c$, which implies $\omega\in\Omega_{\mathrm{FR}}$.
\end{proof}

\begin{remark}[Sharpness of $\Omega_{\mathrm{FR}}$]
\label{rem:sharpness}
Condition $\Omega_{\mathrm{FR}}$ cannot be omitted. On the separable strongly convex quadratic $J(x_1,x_2)=\frac{1}{2}x_1^2+\frac{1}{2}x_2^2$ initialized at $(1,1)$, an exact proximal-gradient rule that selects $S_k=\{1\}$ for all $k$ satisfies Eq. (\ref{eq:descent}) with $x_1^k\to0$, yet $x_2^k=1$ and $R_2^k$ remains bounded away from zero because $\Omega_{\mathrm{FR}}$ is violated on block~$2$.
\end{remark}

For each $i\in[N]$, select a nearest virtual minimizer $z_i^k\in\cT_i^k(X^k)$ satisfying $\|z_i^k-x_i^k\|=R_i^k$, and form the virtual full proximal point $Z^k:=(z_1^k,\ldots,z_N^k)$. By the optimality condition of Eq. (\ref{eq:virtual-prox}), $-G_i^k-D_i^k(z_i^k-x_i^k)\in\partial F_i(z_i^k)$, so separability of $\sum_{i=1}^N F_i(x_i)$ yields
\begin{equation}
\label{eq:pk}
 p_i^k:=\nabla_iH(Z^k)-G_i^k-D_i^k(z_i^k-x_i^k)
 \in \partial_iJ(Z^k),
 \qquad
 p^k:=(p_1^k,\ldots,p_N^k)\in\partial J(Z^k).
\end{equation}

\begin{theorem}[Subgradient bound and cluster-set properties]
\label{thm:cluster}
Suppose the hypotheses of Theorem~\ref{thm:descent} hold, $\omega\in\Omega_{\mathrm{FR}}$, and $e^k\to0$. Let $L$ be a common Lipschitz constant of the partial gradients $\nabla_i H$ on a compact neighborhood of the working set containing $X^k$ and $Z^k$ for all sufficiently large $k$, and set $c_R:=\sqrt{N}L+\overline d$. Then, for all sufficiently large $k$,
\begin{equation}
\label{eq:subgradient}
 \|p^k\|\leq c_R\|Z^k-X^k\|+\|e^k\|\to0,
 \qquad
 \dist(0,\partial J(Z^k))\to0.
\end{equation}
Moreover, the cluster set $\cX'$ of $\{X^k\}$ is nonempty, compact, and connected,
\begin{equation}
\label{eq:cluster-distance}
 \dist(X^k,\cX')\to0,
 \qquad
 J(X')=J_\infty\quad\text{for every }X'\in\cX',
\end{equation}
where $J_\infty:=\lim_{k\to\infty}J(X^k)$, and $J(Z^k)-J(X^k)\to0$.
\end{theorem}

\begin{proof}
By Theorem~\ref{thm:descent} and Proposition~\ref{prop:fr-iff}, $\|Z^k-X^k\|^2=\sum_{i=1}^N(R_i^k)^2\to0$. Since $\{X^k\}$ stays in the compact working set of Assumption~\ref{ass:basic}, both $X^k$ and $Z^k$ eventually lie in a compact neighborhood where every $\nabla_i H$ is $L$-Lipschitz. From Eq. (\ref{eq:pk}), for each $i\in[N]$,
\begin{equation}
\label{eq:pi-bound}
 \|p_i^k\|\leq\|\nabla_iH(Z^k)-\nabla_iH(X^k)\|+\|e_i^k\|+\|D_i^k(z_i^k-x_i^k)\|
 \leq L\|Z^k-X^k\|+\|e_i^k\|+\overline d\|z_i^k-x_i^k\|.
\end{equation}
Applying the triangle inequality in the product norm to Eq. (\ref{eq:pi-bound}) gives $\|p^k\|\leq(\sqrt{N}L+\overline d)\|Z^k-X^k\|+\|e^k\|\to0$, which proves Eq. (\ref{eq:subgradient}) since $p^k\in\partial J(Z^k)$.

Boundedness of $\{X^k\}$ in $\R^n$ implies that $\cX'$ is nonempty and compact, and $\dist(X^k,\cX')\to0$ follows because any subsequence staying $\epsilon$-away from $\cX'$ would admit a further convergent subsequence whose limit lies in $\cX'$. By Theorem~\ref{thm:descent}, $\Phi_k\to J_\infty$ and $\sum_{t=k}^{\infty}\varepsilon_t\to0$ imply $J(X^k)\to J_\infty$ and $\|X^{k+1}-X^k\|\to0$. Along any subsequence $X^{k_j}\to X'\in\cX'$, we also have $Z^{k_j}\to X'$ within $\dom J$; continuity of $J$ on its domain near the working set gives $J(X^{k_j})\to J(X')$ and $J(Z^{k_j})\to J(X')$, whence $J(X')=J_\infty$ and $J(Z^k)-J(X^k)\to0$ by compactness. Finally, $\cX'$ is connected because $\{X^k\}$ is bounded and $\|X^{k+1}-X^k\|\to0$: a partition of $\cX'$ into two disjoint nonempty compact sets at positive distance would force increments bounded away from zero infinitely often.
\end{proof}

\subsection{Virtual-point K{\L} finite-length theory for exact partial gradients}
\label{subsec:exact-kl}

We next establish our central finite-length theorem for exact partial gradients $G_i^k=\nabla_i H(X^k)$ without mandatory sweeps, isolated cluster points, or deterministic terminal objective values. Define for each block $i\in[N]$ the local model and virtual model decrease
\begin{align}
 m_i^k(u)&:=F_i(u)+\langle \nabla_i H(X^k),u-x_i^k\rangle
 +\frac{1}{2}\|u-x_i^k\|_{D_i^k}^2,\label{eq:mk}\\
 h_i^k&:=m_i^k(x_i^k)-m_i^k(z_i^k)+a\|z_i^k-x_i^k\|^2,\label{eq:hi}\\
 h_k&:=\sum_{i=1}^N h_i^k,\qquad h_{S_k}^k:=\sum_{i\in S_k}h_i^k.\label{eq:hk}
\end{align}

\begin{lemma}[Conditional Borel--Cantelli summability transfer]
\label{lem:weighted}
Let $A_k\in\F_{k+1}$ and let $w_k$ be a finite nonnegative $\F_k$-measurable random variable. Suppose $\Pp(A_k\mid\F_k)\geq\pi>0$ almost surely on $\{w_k>0\}$. Then, up to a $\Pp$-null set,
\begin{equation}
\label{eq:weighted}
 \left\{\sum_{k=0}^{\infty}\boldsymbol{1}_{A_k}w_k<\infty\right\}
 =\left\{\sum_{k=0}^{\infty}w_k<\infty\right\}.
\end{equation}
\end{lemma}

\begin{proof}
Set $v_k:=\min\{1,w_k\}$. On a product probability space extension, introduce independent uniform random variables $U_k\sim\mathrm{Unif}[0,1]$ independent of $(\Omega,\F,\Pp)$. Define the enlarged filtration $\mathcal G_k:=\F_k\vee\sigma(U_j:j<k)$ and events $B_k:=A_k\cap\{U_k\leq v_k\}\in\mathcal G_{k+1}$. Because $U_k$ is independent of $\mathcal G_k\vee\sigma(A_k)$ and $v_k$ is $\F_k$-measurable,
\begin{equation}
\label{eq:weighted-bc}
 \Pp(B_k\mid\mathcal G_k)
 =\Ee[\boldsymbol{1}_{A_k}v_k\mid\mathcal G_k]
 =v_k\Pp(A_k\mid\F_k)\geq\pi v_k
\end{equation}
almost surely (including on $\{w_k=0\}$, where $v_k=0$). By the conditional Borel--Cantelli lemma applied to Eq. (\ref{eq:weighted-bc}), $B_k$ occurs infinitely often almost surely on $\{\sum_{k=0}^{\infty}v_k=\infty\}$. Conversely, for any fixed original sample path $\omega\in\Omega$, integrating over the uniform variables alone gives
\begin{equation}
\label{eq:uniform-bc}
 \sum_{k=0}^{\infty}\Pp_U\bigl(B_k(\omega,\cdot)\bigr)
 =\sum_{k=0}^{\infty}\boldsymbol{1}_{A_k}(\omega)v_k(\omega)
 \leq\sum_{k=0}^{\infty}\boldsymbol{1}_{A_k}(\omega)w_k(\omega).
\end{equation}
Whenever the right-hand side of Eq. (\ref{eq:uniform-bc}) is finite, the first Borel--Cantelli lemma implies that $B_k(\omega,\cdot)$ occurs only finitely often for almost every realization of $\{U_k\}$. By Fubini's theorem,
\begin{equation}
\label{eq:fubini-null}
 \Pp\left(\sum_{k=0}^{\infty}v_k=\infty,\quad
 \sum_{k=0}^{\infty}\boldsymbol{1}_{A_k}w_k<\infty\right)=0.
\end{equation}
On $\{\sum_{k=0}^{\infty}v_k<\infty\}$, only finitely many $w_k$ can exceed $1$, so $\sum_{k=0}^{\infty}w_k<\infty$. Since $\boldsymbol{1}_{A_k}w_k\leq w_k$ always holds, Eq. (\ref{eq:weighted}) follows up to a null set.
\end{proof}

\begin{theorem}[Finite trajectory length for randomized block, burst, and parallel updates]
\label{thm:exact}
Suppose Assumption~\ref{ass:basic} holds with exact partial gradients $G_i^k=\nabla_i H(X^k)$. Let $D_i^k$ and the nearest minimizers $z_i^k$ be $\F_k$-measurable prior to sampling $S_k$, and set $x_i^{k+1}=z_i^k$ for $i\in S_k$. Assume that every admissible subset satisfies Eq. (\ref{eq:supp-majorant}) and Eq. (\ref{eq:supp-surplus}) for a common $a>0$. If there exist constants $\kappa,\pi\in(0,1]$ such that
\begin{equation}
 A_k:=\{h_{S_k}^k\geq\kappa h_k\}\in\F_{k+1},\qquad
 \Pp(A_k\mid\F_k)\geq\pi\quad\text{a.s.},
 \label{eq:mass}
\end{equation}
then, almost surely,
\begin{equation}
 \sum_{k=0}^\infty\|X^{k+1}-X^k\|
 \leq\frac{1}{\sqrt a}\sum_{k=0}^\infty\sqrt{h_k}<\infty,
 \qquad \omega\in\Omega_{\mathrm{FR}}.
 \label{eq:exactlength}
\end{equation}
\end{theorem}

\begin{proof}
Write $\Delta_i^k:=z_i^k-x_i^k$ and $\Delta^k:=Z^k-X^k$. Because $z_i^k$ minimizes $m_i^k$ in Eq. (\ref{eq:mk}), $m_i^k(z_i^k)\leq m_i^k(x_i^k)$, so Eq. (\ref{eq:hi}) and Eq. (\ref{eq:hk}) give
\begin{align}
 h_i^k&=m_i^k(x_i^k)-m_i^k(z_i^k)+a\|\Delta_i^k\|^2
 \geq a\|\Delta_i^k\|^2, \label{eq:local-gain}\\
 h_k&=\sum_{i=1}^Nh_i^k\geq a\|\Delta^k\|^2
 \geq a\|d^k\|^2, \label{eq:gain-norm}
\end{align}
where $h_k$ is $\F_k$-measurable because the models and $z_i^k$ are determined before sampling $S_k$.

\emph{Step 1.} Using $d_i^k=\Delta_i^k$ for $i\in S_k$ together with Eq. (\ref{eq:supp-majorant}), Eq. (\ref{eq:supp-surplus}), and Eq. (\ref{eq:mass}), we obtain
\begin{align}
 J(X^k)-J(X^{k+1})
 &\geq\sum_{i\in S_k}\left[m_i^k(x_i^k)-m_i^k(z_i^k)\right]
 +\frac{1}{2}\|d_{S_k}^k\|_{D_{S_k}^k-M_{S_k}^k}^2 \notag\\
 &\geq\sum_{i\in S_k}\left[m_i^k(x_i^k)-m_i^k(z_i^k)+a\|\Delta_i^k\|^2\right]
 =h_{S_k}^k\geq \kappa\boldsymbol{1}_{A_k}h_k.
 \label{eq:gain-drop}
\end{align}
Hence $\{X^k\}$ remains in the compact initial sublevel set and $J(X^k)\downarrow J_\infty$ for a finite path-dependent limit $J_\infty(\omega)$. Summing Eq. (\ref{eq:gain-drop}) gives $\kappa\sum_{k=0}^\infty\boldsymbol{1}_{A_k}h_k\leq J(X^0)-J_\infty<\infty$. Applying Lemma~\ref{lem:weighted} with $w_k=h_k$ yields $\sum_{k=0}^{\infty}h_k<\infty$ almost surely. By Eq. (\ref{eq:gain-norm}),
\begin{equation}
 \sum_{k=0}^{\infty}\sum_{i=1}^N(R_i^k)^2=\sum_{k=0}^{\infty}\|\Delta^k\|^2
 \leq\frac{1}{a}\sum_{k=0}^{\infty}h_k<\infty
 \label{eq:gain-fr}
\end{equation}
almost surely, so $R_i^k\to0$ for every $i\in[N]$, $\omega\in\Omega_{\mathrm{FR}}$ by Proposition~\ref{prop:fr-iff}, $\Delta^k\to0$, and $d^k\to0$.

\emph{Step 2.} Fix any sample path satisfying Step~1. By Theorem~\ref{thm:cluster}, $J\equiv J_\infty$ on the compact cluster set $\cX'$, $J(Z^k)\to J_\infty$, and both $X^k$ and $Z^k$ approach $\cX'$. Let $L_H$ be a Lipschitz constant for $\nabla H$ on a sufficiently small closed $\delta$-neighborhood of the compact working set. Since $\|Z^k-X^k\|\to0$, this neighborhood contains the segments $[X^k,Z^k]$ for all sufficiently large $k$. Then
\begin{align}
 J(X^k)-J(Z^k)
 &\leq\sum_{i=1}^{N}\left[F_i(x_i^k)-F_i(z_i^k)-\langle\nabla_iH(X^k),\Delta_i^k\rangle\right]
 +\frac{L_H}{2}\|\Delta^k\|^2\notag\\
 &= h_k-a\|\Delta^k\|^2+\frac{1}{2}\sum_{i=1}^{N}\|\Delta_i^k\|_{D_i^k}^2
 +\frac{L_H}{2}\|\Delta^k\|^2\notag\\
 &\leq h_k+\frac{\overline d+L_H}{2}\|\Delta^k\|^2
 \leq C_0 h_k,\qquad C_0:=1+\frac{\overline d+L_H}{2a}.
 \label{eq:virtual-gap}
\end{align}
Meanwhile, Eq. (\ref{eq:pk}) with $e^k=0$ and Eq. (\ref{eq:gain-norm}) yield
\begin{equation}
 \dist(0,\partial J(Z^k))
 \leq\|p^k\|\leq (\sqrt{N}L_H+\overline d)\|\Delta^k\|
 \leq C_1\sqrt{h_k},\qquad C_1:=\frac{\sqrt{N}L_H+\overline d}{\sqrt a}.
 \label{eq:virtual-grad}
\end{equation}
For every $X'\in\cX'$, choosing $Z^{k_j}\to X'$ with $J(Z^{k_j})\to J(X')$ and $p^{k_j}\to0$ shows $X'\in\dom\partial J$ by graph closedness. Covering the compact set $\cX'$ by finitely many K{\L} neighborhoods at level $J_\infty$, taking the minimum of their positive value ranges, and summing their concave desingularizing functions yields a uniformized K{\L} function $\varphi$ near $\cX'$.

\emph{Step 3.} Set $r_k:=J(X^k)-J_\infty\geq0$ and introduce the regularized concave desingularizing function
\begin{equation}
\label{eq:reg-psi}
 \psi(s):=2\varphi\left(\frac{s}{2}\right)+\sqrt{s},\qquad
 \psi'(s)=\varphi'\left(\frac{s}{2}\right)+\frac{1}{2\sqrt{s}}\quad(s>0).
\end{equation}
If $r_k>2C_0h_k$, Eq. (\ref{eq:virtual-gap}) ensures $J(Z^k)-J_\infty\geq r_k-C_0h_k>\frac{r_k}{2}>0$; for all sufficiently large such $k$, concavity of $\varphi$ (nonincreasing $\varphi'$), the K{\L} inequality at $Z^k$, and Eq. (\ref{eq:virtual-grad}) give
\begin{equation}
\label{eq:kl-case1}
 1\leq\varphi'\bigl(J(Z^k)-J_\infty\bigr)\dist(0,\partial J(Z^k))
 \leq C_1\varphi'\left(\frac{r_k}{2}\right)\sqrt{h_k}
 \leq C_1\psi'(r_k)\sqrt{h_k}.
\end{equation}
If instead $0<r_k\leq 2C_0h_k$, Eq. (\ref{eq:reg-psi}) directly yields
\begin{equation}
\label{eq:kl-case2}
 \psi'(r_k)\sqrt{h_k}\geq\frac{\sqrt{h_k}}{2\sqrt{r_k}}
 \geq\frac{1}{2\sqrt{2C_0}},
\end{equation}
even if $J(Z^k)\leq J_\infty$. Letting $c:=\min\{\frac{1}{C_1},\frac{1}{2\sqrt{2C_0}}\}>0$, concavity of $\psi$ together with Eq. (\ref{eq:gain-drop}), Eq. (\ref{eq:kl-case1}), and Eq. (\ref{eq:kl-case2}) gives, for all sufficiently large $k$ with $r_k>0$,
\begin{equation}
 \psi(r_k)-\psi(r_{k+1})
 \geq\psi'(r_k)(r_k-r_{k+1})
 \geq\kappa\boldsymbol{1}_{A_k}\psi'(r_k)h_k
 \geq c\kappa\boldsymbol{1}_{A_k}\sqrt{h_k}.
 \label{eq:gain-telescope}
\end{equation}
When $r_k=0$, Eq. (\ref{eq:gain-drop}) implies $\boldsymbol{1}_{A_k}h_k=0$ and $r_{k+1}=0$, so Eq. (\ref{eq:gain-telescope}) holds trivially without differentiating at zero. Summing Eq. (\ref{eq:gain-telescope}) from a sufficiently large $K$ to $M$ gives $c\kappa\sum_{k=K}^M\boldsymbol{1}_{A_k}\sqrt{h_k}\leq\psi(r_K)-\psi(r_{M+1})\leq\psi(r_K)<\infty$. Because this holds for almost every sample path, applying Lemma~\ref{lem:weighted} a second time with the $\F_k$-measurable weights $w_k=\sqrt{h_k}$ (which require no knowledge of $J_\infty(\omega)$ or $\varphi$ at step $k$) yields $\sum_{k=0}^{\infty}\sqrt{h_k}<\infty$ almost surely. Combining with Eq. (\ref{eq:gain-norm}) proves Eq. (\ref{eq:exactlength}).
\end{proof}

Because the K{\L} telescoping estimate in Eq. (\ref{eq:gain-telescope}) is executed pathwise with respect to each trajectory's own limit $J_\infty(\omega)$ while Lemma~\ref{lem:weighted} acts solely on $\sqrt{h_k}$, sample paths from a single initialization may converge with positive probability to critical basins at distinct objective levels $J_\infty(\omega)$. This removes the constant-limit hypothesis of~\citet{zhang2026inexact} while handling non-isolated critical continua and $\ell_0$ indicator constraints beyond~\citet{perez2025randomized} and~\citet{yang2026error}.

\begin{remark}[Subset-dependent backtracking]\label{rem:backtracking}
The finite-length argument of Theorem~\ref{thm:exact} also applies when the accepted metric depends on the subset. Retain the assumptions on $J$ and the compact initial sublevel set. Before sampling, let each candidate $S$ determine an $\F_k$-measurable increment $d_S^k$, extended by zero outside $S$. For $\rho>0$, set $a=\frac{\rho}{2}$ and use the actual decrease
\begin{equation}\label{eq:actual}
 H_S^k:=J(X^k)-J(X^k+d_S^k)\geq a\|d_S^k\|^2,\qquad
 G_k:=H_{S_k}^k=J(X^k)-J(X^{k+1}).
\end{equation}
If a multiple-block trial fails the decrease test at the backtracking limit, set $d_S^k=0$. For each singleton, use an accepted exact proximal step with $\underline d I\preceq D_{\{i\}}^k\preceq\overline d I$, where $0<\underline d\leq\overline d<\infty$. Define
\begin{align}
 \Delta^k&=\sum_i d_{\{i\}}^k,\quad Z^k=X^k+\Delta^k,\quad
 h_k=\sum_i H_{\{i\}}^k\geq a\|\Delta^k\|^2,\label{eq:singleton}\\
 A_k&=\{G_k\geq\kappa h_k\},\qquad
 \Pp(A_k\mid\F_k)\geq\pi>0,\qquad 0<\kappa\leq1.\label{eq:singletonprob}
\end{align}
The probability bound holds with $\kappa=\frac{1}{N}$ if every singleton has conditional probability at least $\pi$, since a largest singleton decrease is at least $\frac{h_k}{N}$.
\end{remark}

\begin{proof}
By Eq. (\ref{eq:actual}), $J(X^k)\downarrow J_\infty$ and
\begin{equation}\label{eq:actsum}
 \kappa\sum_k\boldsymbol{1}_{A_k}h_k\leq\sum_kG_k=J(X^0)-J_\infty<\infty .
\end{equation}
Lemma~\ref{lem:weighted} gives $\sum_k h_k<\infty$ almost surely. Thus $\Delta^k\to0$ by Eq. (\ref{eq:singleton}). Fix such a trajectory. For large $k$, let $L_H$ bound the Lipschitz constant of $\nabla H$ along the trial segments near the compact sublevel set. Write
\begin{equation}
 R_k(v)=H(X^k+v)-H(X^k)-\langle\nabla H(X^k),v\rangle,\qquad
 |R_k(v)|\leq\frac{L_H}{2}\|v\|^2 .
\end{equation}
The block terms cancel by separability and the linear terms cancel by Eq. (\ref{eq:singleton}). Hence
\begin{align}
 |J(X^k)-J(Z^k)-h_k|
 &=\left|\sum_i R_k(d_{\{i\}}^k)-R_k(\Delta^k)\right|\notag\\
 &\leq\frac{L_H}{2}\left(\sum_i\|d_{\{i\}}^k\|^2+\|\Delta^k\|^2\right)
 \leq\frac{L_H}{a}h_k .\label{eq:actualgap}
\end{align}
In particular, $J(Z^k)\to J_\infty$. By singleton optimality, with $D^k$ the block diagonal matrix of the singleton metrics,
\begin{align}
 p^k&=\nabla H(Z^k)-\nabla H(X^k)-D^k\Delta^k\in\partial J(Z^k),\notag\\
 \dist(0,\partial J(Z^k))&\leq\|p^k\|\leq (L_H+\overline d)\|\Delta^k\|
 \leq (L_H+\overline d)\sqrt{\frac{h_k}{a}}.\label{eq:actualgrad}
\end{align}
As in Theorem~\ref{thm:exact}, the cluster set admits a uniform K{\L} inequality at its common value $J_\infty$. Let $r_k=J(X^k)-J_\infty$, $C_0=1+\frac{L_H}{a}$ and $C_1=\frac{L_H+\overline d}{\sqrt a}$. For large $k$ with $r_k>0$, $h_k=0$ would give $Z^k=X^k$ and $p^k=0$, contradicting the K{\L} inequality. By Eq. (\ref{eq:actualgap}), Eq. (\ref{eq:actualgrad}) and the two cases in Eq. (\ref{eq:kl-case1}) and Eq. (\ref{eq:kl-case2}), the function in Eq. (\ref{eq:reg-psi}) satisfies
\begin{align}
 \psi'(r_k)\sqrt{h_k}
 &\geq c:=\min\left\{\frac{1}{C_1},\frac{1}{2\sqrt{2C_0}}\right\}>0,\notag\\
 D_k:=\psi(r_k)-\psi(r_{k+1})
 &\geq\psi'(r_k)G_k\geq c\frac{G_k}{\sqrt{h_k}}
 \geq c\kappa\boldsymbol{1}_{A_k}\sqrt{h_k}.\label{eq:actpsi}
\end{align}
If $r_k=0$, then $0\leq a\|d_{S_k}^k\|^2\leq G_k\leq r_k=0$, so $D_k=0$ and the last bound also holds. Summing and applying Lemma~\ref{lem:weighted} with $w_k=\sqrt{h_k}$ gives $\sum_k\sqrt{h_k}<\infty$ almost surely. For $r_k>0$, Eq. (\ref{eq:actpsi}) gives
\begin{equation}
 2\sqrt{G_k}\leq\sqrt{h_k}+\frac{G_k}{\sqrt{h_k}}
 \leq\sqrt{h_k}+\frac{D_k}{c}.
\end{equation}
The bound by the last expression is immediate at $r_k=0$. Consequently, for sufficiently large $K$,
\begin{equation}\label{eq:actlength}
 2\sqrt a\sum_{k=K}^M\|X^{k+1}-X^k\|
 \leq 2\sum_{k=K}^M\sqrt{G_k}
 \leq\sum_{k=K}^{\infty}\sqrt{h_k}+\frac{\psi(r_K)}{c}<\infty .
\end{equation}
Letting $M\to\infty$ proves finite length. The limit is critical by Eq. (\ref{eq:actualgrad}) and convergence of the function values.
\end{proof}

\subsection{Augmented Lyapunov K{\L} analysis for updates with memory}
\label{subsec:augmented-kl}

For variance-reduced or finite-memory stochastic gradient estimators, we adjoin the estimator state to $X^k$ within an augmented vector $Y^k$ governed by a Lyapunov potential $\cE$.

\begin{assumption}[Augmented K{\L} potential]
\label{ass:kernel}
There exist a bounded finite-dimensional state sequence $\{Y^k\}$ containing $X^k$ as its $X$-component, a proper lower semicontinuous K{\L} function $\cE$, constants $a_0,b_0,Q>0$, and nonnegative coefficients $\alpha_{k,j}$ for $0\leq j<k$. Set
\begin{equation}
\label{eq:transport}
 \delta_j:=\|Y^{j+1}-Y^j\|,
 \qquad
 \Theta_k:=\sum_{j=0}^{k-1}\alpha_{k,j}\delta_j,
 \qquad
 \sup_{j\geq0}\sum_{k=j+1}^{\infty}\alpha_{k,j}\leq Q.
\end{equation}
Every cluster point $Y'$ of $\{Y^k\}$ lies in $\dom\partial\cE$ and satisfies $\cE(Y')=\lim_{k\to\infty}\cE(Y^k)$. For all sufficiently large $k$,
\begin{align}
\cE(Y^{k+1})+a_0\delta_k^2&\leq\cE(Y^k),
\label{eq:kernel-descent}\\
\dist(0,\partial\cE(Y^k))&\leq b_0\Theta_k,
\label{eq:kernel-error}
\end{align}
$\cE(Y^k)-J(X^k)\to0$, and the projections of the cluster points of $\{Y^k\}$ onto the $X$-coordinates form $\cX'$. Choosing $\alpha_{k,j}=1$ on a fixed trailing window recovers standard finite-memory bounds.
\end{assumption}

\begin{theorem}[Finite trajectory length under an augmented potential]
\label{thm:finite-length}
Under Assumption~\ref{ass:kernel}, the augmented sequence has finite length:
\begin{equation}
\label{eq:finite-length}
 \sum_{k=0}^{\infty}\|X^{k+1}-X^k\|
 \leq\sum_{k=0}^{\infty}\|Y^{k+1}-Y^k\|<\infty.
\end{equation}
Therefore, $\{X^k\}$ is Cauchy and converges on every trajectory satisfying Assumption~\ref{ass:kernel}.
\end{theorem}

\begin{proof}
Let $\cE_\infty:=\lim_{k\to\infty}\cE(Y^k)$ and $r_k:=\cE(Y^k)-\cE_\infty\geq0$. If $r_k=0$ at some sufficiently large $k$ where Eq. (\ref{eq:kernel-descent}) holds, then $\delta_j=0$ for all $j\geq k$ and Eq. (\ref{eq:finite-length}) is immediate. Otherwise $r_k>0$ for all large $k$. Because $\{Y^k\}$ is bounded and every cluster point $Y'$ lies in $\dom\partial\cE$ with $\cE(Y')=\cE_\infty$, uniformizing the K{\L} property over the compact cluster set yields a concave desingularizing function $\varphi$ such that $\varphi'(r_k)\dist(0,\partial\cE(Y^k))\geq1$ for all sufficiently large $k\geq K$. Concavity of $\varphi$ together with Eq. (\ref{eq:kernel-descent}) and Eq. (\ref{eq:kernel-error}) implies $\Theta_k>0$ and
\begin{equation}
\label{eq:aug-kl-step}
 \varphi(r_k)-\varphi(r_{k+1})
 \geq\varphi'(r_k)(r_k-r_{k+1})
 \geq\frac{a_0\delta_k^2}{b_0\Theta_k}.
\end{equation}
Applying the arithmetic--geometric mean inequality with $\theta=\frac{1}{Q}>0$ to Eq. (\ref{eq:aug-kl-step}) gives
\begin{equation}
\label{eq:aug-amgm}
 2\delta_k\leq\frac{1}{Q}\Theta_k
 +\frac{b_0Q}{a_0}\bigl[\varphi(r_k)-\varphi(r_{k+1})\bigr].
\end{equation}
By the column-sum bound in Eq. (\ref{eq:transport}), for any $M\geq K$,
\begin{equation}
\label{eq:aug-colsum}
 \sum_{k=K}^{M}\Theta_k
 =\sum_{k=K}^{M}\sum_{j=0}^{k-1}\alpha_{k,j}\delta_j
 \leq Q\sum_{j=0}^{K-1}\delta_j+Q\sum_{j=K}^{M-1}\delta_j.
\end{equation}
Summing Eq. (\ref{eq:aug-amgm}) from $k=K$ to $M$, substituting Eq. (\ref{eq:aug-colsum}), and canceling $\sum_{j=K}^{M-1}\delta_j$ yields
\begin{equation}
\label{eq:aug-final-sum}
 \sum_{k=K}^{M}\delta_k+\delta_M
 \leq\sum_{j=0}^{K-1}\delta_j+\frac{b_0Q}{a_0}\varphi(r_K).
\end{equation}
Letting $M\to\infty$ in Eq. (\ref{eq:aug-final-sum}) proves $\sum_{k=0}^{\infty}\delta_k<\infty$, and $\|X^{k+1}-X^k\|\leq\delta_k$ gives Eq. (\ref{eq:finite-length}).
\end{proof}

\subsection{Whole-sequence stochastic convergence and quantitative tail rates}
\label{subsec:global-stochastic}

Combining Theorems~\ref{thm:exact} and~\ref{thm:finite-length} establishes whole-sequence stochastic convergence in measure, almost uniformly, and, under a common deterministic compact bound, in $L^p$ and $p$-Wasserstein distance for every finite $p\geq1$.

\begin{theorem}[Whole-sequence stochastic convergence]
\label{thm:global}
Suppose either the hypotheses of Theorem~\ref{thm:exact} hold or Assumptions~\ref{ass:basic} and~\ref{ass:kernel} hold almost surely with $\Pp(\Omega_{\mathrm{FR}})=1$ and $e^k\to0$ almost surely. Then:
\begin{enumerate}
 \item \emph{Measurable whole-sequence limit.} There exists a measurable random variable $X^\star:\Omega\to\R^n$ such that $X^k(\omega)\to X^\star(\omega)$ for almost every $\omega\in\Omega$.
 \item \emph{Almost-sure criticality.} The event $\mathcal N:=\{\omega\in\Omega:X^\star(\omega)\notin\crit J\}$ belongs to $\F$ and satisfies $\Pp(\mathcal N)=0$.
 \item \emph{Almost-uniform, $L^p$, and Wasserstein convergence.} The sequence $\{X^k\}$ converges almost uniformly to $X^\star$. Furthermore, if $\{X^k\}$ lies almost surely in a common deterministic compact set $K\subset\R^n$, then
 \begin{equation}
 \label{eq:lp-wasserstein}
  \Ee\|X^k-X^\star\|^p\to0,
  \qquad
  W_p\bigl(\mathcal L(X^k),\mathcal L(X^\star)\bigr)\to0
  \quad\text{for every }1\leq p<\infty.
 \end{equation}
\end{enumerate}
\end{theorem}

\begin{proof}
Under Theorem~\ref{thm:exact}, both $\sum_{k=0}^{\infty}\|d^k\|<\infty$ and $\omega\in\Omega_{\mathrm{FR}}$ hold almost surely (with $e^k\equiv0$); under the second set of hypotheses, Theorem~\ref{thm:finite-length} gives $\sum_{k=0}^{\infty}\|d^k\|<\infty$ almost surely while $\Pp(\Omega_{\mathrm{FR}})=1$ and $e^k\to0$ hold by assumption. In either case,
\begin{equation}
\label{eq:l1-to-l2-res}
 \sum_{k=0}^{\infty}\sum_{i\in S_k}(R_i^k)^2
 \leq\sum_{k=0}^{\infty}\|d^k\|^2
 \leq\left(\sum_{k=0}^{\infty}\|d^k\|\right)^2<\infty
\end{equation}
almost surely. Let $C\in\F$ be the full-measure event on which Assumption~\ref{ass:basic}, finite trajectory length, $\Omega_{\mathrm{FR}}$, and $e^k\to0$ all hold. On $C$, $\{X^k(\omega)\}$ is Cauchy, so Lemma~\ref{lem:measurable-limit} furnishes a measurable limit $X^\star$ agreeing with $\lim_{k\to\infty}X^k(\omega)$ on $C$.

Fix $\omega\in C$. By Eq. (\ref{eq:l1-to-l2-res}) and Proposition~\ref{prop:fr-iff}, $Z^k(\omega)-X^k(\omega)\to0$, whence $Z^k(\omega)\to X^\star(\omega)$. By Eq. (\ref{eq:pk}), $p^k(\omega)\in\partial J(Z^k(\omega))$ and $p^k(\omega)\to0$ by continuity of $\nabla H$, uniform boundedness of the metrics and $e^k(\omega)\to0$. Moreover, comparing $z_i^k\in\cT_i^k(X^k)$ in Eq. (\ref{eq:virtual-prox}) against any fixed $u_i\in\dom F_i$ yields
\begin{equation}
\label{eq:fi-upper}
 F_i(z_i^k)\leq F_i(u_i)+\langle G_i^k,u_i-z_i^k\rangle+\frac{1}{2}\|u_i-x_i^k\|_{D_i^k}^2.
\end{equation}
Boundedness of $\{G_i^k\}$ and $\{D_i^k\}$ along $\omega$ and lower semicontinuity of $F_i$ first give $F_i(x_i^\star)<\infty$; setting $u_i=x_i^\star$ in Eq. (\ref{eq:fi-upper}) then gives $F_i(x_i^\star)\leq\liminf_{k\to\infty}F_i(z_i^k)\leq\limsup_{k\to\infty}F_i(z_i^k)\leq F_i(x_i^\star)$, so $J(Z^k(\omega))\to J(X^\star(\omega))$. Graph closedness of $\partial J$ therefore yields $0\in\partial J(X^\star(\omega))$. Because $X^\star$ is measurable and $\crit J$ is Borel, $\mathcal N\in\F$ and $\mathcal N\subseteq C^c$, proving $\Pp(\mathcal N)=0$.

Since $\Pp(\Omega)=1<\infty$, Egorov's theorem converts almost-sure convergence into almost-uniform convergence. Finally, if $X^k\in K$ almost surely for a deterministic compact set $K$ of diameter $D:=\operatorname{diam}(K)<\infty$, then $X^\star\in K$ almost surely and $\|X^k-X^\star\|^p\leq D^p$. Dominated convergence gives $\Ee\|X^k-X^\star\|^p\to0$, and using the joint law of $(X^k,X^\star)$ as an admissible coupling in Eq. (\ref{eq:wasserstein-def}) yields
\begin{equation}
\label{eq:wp-coupling-bound}
 W_p^p\bigl(\mathcal L(X^k),\mathcal L(X^\star)\bigr)
 \leq\Ee\|X^k-X^\star\|^p\to0.
\end{equation}
\end{proof}

\begin{corollary}[Hierarchy of stochastic convergence]
\label{cor:hierarchy}
Under Theorem~\ref{thm:global}, $X^k\to X^\star$ almost surely, almost uniformly, in probability, in measure, and in distribution. When $\{X^k\}$ lies almost surely in a common deterministic compact set, convergence also holds in mean, in mean square, strongly in $L^p$, and in $p$-Wasserstein distance for every $1\leq p<\infty$.
\end{corollary}

\begin{proof}
Almost-uniform convergence implies almost-sure convergence on a full-measure event, which in turn implies convergence in probability (equivalently, in measure on a probability space) and in distribution. Taking $p=1$ and $p=2$ in Eq. (\ref{eq:lp-wasserstein}) yields convergence in mean and in mean square, alongside strong $L^p$ and $W_p$ convergence for all $1\leq p<\infty$.
\end{proof}

\begin{corollary}[Quantitative almost-uniform convergence rate]
\label{cor:au-rate}
Let $\Delta_k:=\sup_{j\geq k}\|X^j-X^\star\|$. If there exist $p\geq1$, $C>0$, and $r\in(0,1)$ such that
\begin{equation}
\label{eq:tail-rate}
 \Ee[\Delta_k^p]\leq Cr^k,
\end{equation}
then, for every $\rho\in(r,1)$ and $\delta>0$, there exist $K\in\N$ and $E_\delta\in\F$ with $\Pp(E_\delta)<\delta$ such that
\begin{equation}
\label{eq:au-rate}
 \sup_{j\geq k}\|X^j(\omega)-X^\star(\omega)\|
 \leq \rho^{\frac{k}{p}}
 \quad\text{for all }k\geq K\text{ and }\omega\notin E_\delta.
\end{equation}
\end{corollary}

\begin{proof}
By Markov's inequality and Eq. (\ref{eq:tail-rate}),
\begin{equation}
\label{eq:markov-tail}
 \Pp\bigl\{\Delta_k>\rho^{\frac{k}{p}}\bigr\}
 \leq \rho^{-k}\Ee[\Delta_k^p]
 \leq C\left(\frac{r}{\rho}\right)^k.
\end{equation}
Choose $K\in\N$ large enough that $\sum_{k=K}^{\infty}C(\frac{r}{\rho})^k<\delta$, and set $E_\delta:=\bigcup_{k=K}^{\infty}\{\Delta_k>\rho^{\frac{k}{p}}\}$. The union bound applied to Eq. (\ref{eq:markov-tail}) gives $\Pp(E_\delta)<\delta$, and Eq. (\ref{eq:au-rate}) holds simultaneously for all $k\geq K$ on $\Omega\setminus E_\delta$.
\end{proof}

\subsection{Verification of representative sweep-free schedules}
\label{subsec:schedules}

We now identify when the sweep-free schedules in Table~\ref{tab:schedules} satisfy the conditions of Theorems~\ref{thm:exact}, \ref{thm:finite-length}, and~\ref{thm:global}.

For exact partial gradients, let $i_k\in[N]$ be the smallest index attaining $\max_{i\in[N]}h_i^k$. Because $h_i^k$ is $\F_k$-measurable, $i_k$ is $\F_k$-measurable and satisfies
\begin{equation}
\label{eq:max-block-share}
 i_k\in S_k\quad\Longrightarrow\quad h_{S_k}^k\geq h_{i_k}^k\geq \frac{1}{N}h_k.
\end{equation}
Therefore, $\Pp(i_k\in S_k\mid\F_k)\geq\pi>0$ guarantees Eq. (\ref{eq:mass}) in Theorem~\ref{thm:exact} with $\kappa=\frac{1}{N}$:
\begin{enumerate}
\item \emph{Random Block:} Drawing a single block with probabilities $p_i>0$ satisfies Eq. (\ref{eq:mass}) with $\pi=\min_{i\in[N]}p_i$.
\item \emph{Random Burst Block (Sticky Markov chain):} Starting from an initial draw from $p=(p_1,\ldots,p_N)$ with $p_i>0$, at each step refresh the active block with probability $\gamma\in(0,1]$ via a fresh draw from $p$ and otherwise retain the active block. Conditioning on $\F_k$ gives $\Pp(i_k\in S_k\mid\F_k)\geq\gamma\min_{i\in[N]}p_i>0$. Moreover, when $\gamma<1$, disjoint windows of any fixed length $q\in\N$ have independent no-refresh events of positive probability $(1-\gamma)^q>0$, so intersecting over all $q\in\N$ shows that arbitrarily long single-block bursts occur almost surely.
\item \emph{Random Parallel and history-dependent mixtures:} Sampling a uniform subset of size $s\in[N]$ yields $\Pp(i_k\in S_k\mid\F_k)=\frac{s}{N}$; more generally, any correlated subset law whose conditional block-inclusion probabilities are bounded below by $\pi>0$ suffices. Mixing an arbitrary $\F_k$-adapted distribution with weight $1-\beta$ and a fixed full-support distribution $p$ with weight $\beta\in(0,1]$ yields $\pi=\beta\min_{i\in[N]}p_i$.
\end{enumerate}

\begin{proposition}[Active-set parallel updates without mandatory sweeps]
\label{prop:active-parallel}
Suppose Assumption~\ref{ass:basic} holds with exact partial gradients $G_i^k=\nabla_i H(X^k)$, nearest-point proximal selection in Eq. (\ref{eq:update}), and joint-majorant conditions in Eq. (\ref{eq:supp-majorant}) and Eq. (\ref{eq:supp-surplus}). Define the active-set parallel rule
\begin{equation}
\label{eq:active-parallel}
 S_k:=\{i\in[N]:R_i^k>0\},
\end{equation}
terminating if $S_k=\varnothing$. Then $\Omega_{\mathrm{FR}}=\Omega$, and Assumption~\ref{ass:kernel} holds with $Y^k=X^k$, $\cE=J$, $\alpha_{k,k-1}=1$, and $Q=1$, without imposing any bounded sweep window across blocks.
\end{proposition}

\begin{proof}
By Eq. (\ref{eq:active-parallel}), $U_{i,m}^k\subseteq A_i^k$ for all $i$ and $m$, so $\Omega_{\mathrm{FR}}=\Omega$. If $i\notin S_k$, then $R_i^k=0$ and $x_i^k\in\cT_i^k(X^k)$, allowing $z_i^k=x_i^k$; if $i\in S_k$, nearest-point selection sets $x_i^{k+1}=z_i^k$. Hence $Z^k=X^{k+1}$. Theorem~\ref{thm:descent} with $\varepsilon_k=0$ yields $J(X^{k+1})+\frac{a}{2}\|X^{k+1}-X^k\|^2\leq J(X^k)$. Furthermore, Eq. (\ref{eq:pk}) with $Z^k=X^{k+1}$ and $G_i^k=\nabla_i H(X^k)$ gives $p_i^k=\nabla_i H(X^{k+1})-\nabla_i H(X^k)-D_i^k(x_i^{k+1}-x_i^k)\in\partial_i J(X^{k+1})$, so Lipschitz continuity of $\nabla H$ and $\|D_i^k\|\leq\overline d$ yield $\dist(0,\partial J(X^{k+1}))\leq(\sqrt{N}L+\overline d)\|X^{k+1}-X^k\|$. Compactness of the working set, domain continuity of $J$, and graph closedness verify all clauses of Assumption~\ref{ass:kernel} with one-step memory ($Q=1$), while allowing converged blocks to remain inactive forever.
\end{proof}

\begin{proposition}[Conditional activation criterion for $\Omega_{\mathrm{FR}}$]
\label{prop:conditional-activation}
Suppose $U_{i,m}^k\in\F_k$, $A_i^k\in\F_{k+1}$, and for each $i\in[N]$ there exists $\pi_i>0$ such that
\begin{equation}
\label{eq:cond-act}
 \Pp(A_i^k\mid\F_k)\geq\pi_i
 \quad\text{almost surely on }U_{i,m}^k
\end{equation}
for all $k\geq0$ and $m\in\N$. Then $\Pp(\Omega_{\mathrm{FR}})=1$.
\end{proposition}

\begin{proof}
Fix $i\in[N]$ and $m\in\N$. On $\{\omega:U_{i,m}^k\text{ occurs infinitely often}\}$, Eq. (\ref{eq:cond-act}) implies $\sum_{k=0}^{\infty}\Pp(U_{i,m}^k\cap A_i^k\mid\F_k)\geq\pi_i\sum_{k=0}^{\infty}\boldsymbol{1}_{U_{i,m}^k}=+\infty$, so the conditional Borel--Cantelli lemma ensures that $U_{i,m}^k\cap A_i^k$ occurs infinitely often almost surely. Intersecting over $i\in[N]$ and $m\in\N$ yields $\Pp(\Omega_{\mathrm{FR}})=1$.
\end{proof}

For inexact gradient estimators, Proposition~\ref{prop:conditional-activation} certifies $\Pp(\Omega_{\mathrm{FR}})=1$ for the random single-block, sticky-burst, and parallel-subset sampling laws whenever $R_i^k$ is $\F_k$-measurable (and greedy maximum-residual selection satisfies $\Omega_{\mathrm{FR}}$ deterministically under Eq. (\ref{eq:descent}) since $\max_{i\in[N]}(R_i^k)^2\leq\sum_{i\in S_k}(R_i^k)^2$). Under Assumptions~\ref{ass:basic} and~\ref{ass:kernel} with $\Pp(\Omega_{\mathrm{FR}})=1$, the following two stochastic constructions address the gradient error condition in Theorem~\ref{thm:global}:
\begin{enumerate}
 \item \emph{Progressive mini-batches:} If $\sum_{k=0}^{\infty}\Ee[\|e^k\|^2]<\infty$, Tonelli's theorem implies $\Ee[\sum_{k=0}^{\infty}\|e^k\|^2]<\infty$, so $e^k\to0$ almost surely and the Young perturbations $\varepsilon_k=\frac{1}{2a}\|e_{S_k}^k\|^2$ in Theorem~\ref{thm:descent} are summable almost surely.
 \item \emph{Variance-reduced and sample-reuse bursts:} Adjoining a finite-horizon reference state to $Y^k$ yields $Q=q$ in Eq. (\ref{eq:transport}) whenever the relative subgradient error is bounded by $b_0\sum_{j=\max\{0,k-q\}}^{k-1}\delta_j$. For Sample-Reuse Stochastic Burst, holding mini-batch $B_t$ across $q_t$ consecutive local steps loses conditional unbiasedness after the first step, but if the uniform batch error on the compact working set $K$ satisfies
 \begin{equation}
 \label{eq:sample-reuse-err}
  \sup_{X\in K}\|G_{B_t}(X)-\nabla H(X)\|\leq\xi_t,
  \qquad
  \sum_{t=0}^{\infty}q_t\xi_t^2<\infty,
 \end{equation}
 then $\xi_t\to0$, so $e^k\to0$ and the accumulated descent perturbations are summable. The finite-length conclusion follows from Assumption~\ref{ass:kernel} via Theorem~\ref{thm:finite-length}.
\end{enumerate}

\section{Experiments}
\label{sec:experiments}

We evaluate the proposed sweep-free schedules on $\ell_0$-SNMF and $\ell_0$-SNCP across four real-world benchmarks to investigate three questions: (i)~wall-clock objective reduction across 16 deterministic, repeated-block, and stochastic methods under identical time budgets (Sections~\ref{subsec:exp-problems}--\ref{subsec:exp-main}); (ii)~the isolated effect of block selection under matched spectral stepsizes without caching or unequal mode weights (Section~\ref{subsec:ablation}); and (iii)~empirical single-factor activation waits during exact-gradient trajectories (Section~\ref{subsec:mechanism}).

\subsection{Test problems and intermediate contraction reuse}
\label{subsec:exp-problems}

Given a nonnegative data matrix $M\in\mathbb{R}^{m\times n}_+$, we consider $\ell_0$-SNMF:
\begin{equation}
\label{eq:snmf}
\begin{aligned}
\min_{U,V\geq 0}\quad &\frac{1}{2}\|M-UV\|_F^2+
\frac{\lambda}{2}\big(\|U\|_F^2+\|V\|_F^2\big)\\
\mathrm{s.t.}\quad &\|U\|_0\leq s_U,\quad \|V\|_0\leq s_V,
\end{aligned}
\end{equation}
where $U\in\mathbb{R}^{m\times r}$ and $V\in\mathbb{R}^{r\times n}$. Consecutive gradient evaluations for $U$ with $V$ held fixed evaluate $VV^{\mathsf T}$ and $MV^{\mathsf T}$ only once at the start of the burst; symmetrically, repeated updates of $V$ reuse $U^{\mathsf T}U$ and $U^{\mathsf T}M$.

For an order-$d$ nonnegative tensor $\mathcal M$, we consider $\ell_0$-SNCP:
\begin{equation}
\label{eq:sncp}
\begin{aligned}
\min_{A_1,\ldots,A_d\geq 0}\quad &
\frac{1}{2}\big\|\mathcal M-[\![A_1,\ldots,A_d]\!]\big\|_F^2
+\frac{\lambda}{2}\sum_{i=1}^d\|A_i\|_F^2\\
\mathrm{s.t.}\quad &\|A_i\|_0\leq s_i,\quad i=1,\ldots,d,
\end{aligned}
\end{equation}
where $[\![A_1,\ldots,A_d]\!]$ denotes the sum of the $r$ rank-one outer products of the factor columns. Consecutive updates of mode $A_i$ reuse the Gram matrices of the remaining factors together with the matricized-tensor Khatri--Rao product between the mode-$i$ unfolding of $\mathcal M$ and the fixed factors. In Eq. (\ref{eq:snmf}) and Eq. (\ref{eq:sncp}), we set $\lambda=10^{-6}$ (ensuring compact sublevel sets) and restrict each factor of $n$ entries to at most $s=\lfloor0.3n\rfloor$ nonzero entries.

\subsection{Implementation and compared methods}
\label{subsec:exp-settings}

All methods were implemented in MATLAB on an Intel Core i7-10850H processor using a two-thread pool and Tensor Toolbox~3.5 for tensor contractions. We evaluate Semeion ($256\times1593$, $r=12$) and Lymphography ($144\times148$, $r=8$) for Eq. (\ref{eq:snmf}) under a $30$-second wall-clock budget, and Gas Flow ($16\times27\times58$, $r=8$) and Flow Injection ($15\times100\times89$, $r=8$) for Eq. (\ref{eq:sncp}) under a $40$-second wall-clock budget. For Lymphography, we removed the class labels and used eight binary indicators for each of the 18 attributes, retaining all 144 rows. For Flow Injection, we stacked $X$ and $X_s$ vertically and reshaped the result in column-major order to $15\times100\times89$ before scaling. Matrices were scaled by their maximum entries, Gas Flow was used at its original scale, and Flow Injection was rescaled to $[0,1]$ via its extremal entries. For each dataset, we generated 30 paired random initializations using \texttt{sprand} with density $\frac{s}{2n}$, applying the identical Euclidean nonnegative $\ell_0$ projection (zeroing negative entries and retaining the $s$ largest positive entries) across all algorithms. Objective trajectories were sampled every $0.1$ seconds to compute means and interquartile ranges over the 30 runs.

We compare seven external baselines---PALM~\citep{bolte2014palm}, random permutation per sweep (Shuffle), repeated-block IBPG~\citep{hien2020ibpg} (updating each block twice per bounded sweep), full synchronous updates (Jacobi), TITAN~\citep{hien2023titan}, Bregman BPALM~\citep{ahookhosh2021bpalm} (with a quadratic kernel), and SARAH-based SPRING~\citep{driggs2020spring} (applied across all three tensor modes)---against nine schedules from our framework: Random Block (RB), synchronous Random Parallel (RP), single-block Burst, parallel P-Burst, SVRG-based stochastic variants (SRB, full-parallel SFP, and SRP), Adaptive sampling based on trial objective decreases or recent squared block displacements, and fixed-probability Control. Inertial parameters in IBPG and TITAN were set to zero to isolate block scheduling and majorization. PALM, Shuffle, and Jacobi used an initial stepsize denominator of $1.1(\|\mathrm{Gram}_i\|_F+\lambda)$. SPRING used the larger of the sampled curvature estimate and the epoch-start curvature on mini-batch steps and the full-block estimate on refresh steps. We scaled these estimates by $2$ on Semeion, Lymphography, and Gas Flow and by $4$ on Flow Injection.

\paragraph{Backtracking in Burst and P-Burst.}
Burst on Flow Injection and P-Burst on Lymphography and Flow Injection satisfy the backtracking extension of Theorem~\ref{thm:exact} in Remark~\ref{rem:backtracking}. Each singleton uses a proximal projection with initial denominator $\eta L_i$, where $\eta\in\{0.1,0.2\}$ and $L_i\geq\lambda$ bounds the block curvature. A trial with denominator $d$ and increment $v$ gives
\begin{equation}\label{eq:burstaccept}
 J(X)-J(X+v)\geq\frac{d-L_i}{2}\|v\|^2
 \geq\frac{\rho}{2}\|v\|^2\quad\text{if }d\geq L_i+\rho .
\end{equation}
With $\rho=10^{-12}$, at most four doublings suffice since $1.6L_i\geq L_i+\rho$. Thus the singleton denominators are bounded below by $0.1\lambda$ and above by a common constant on the compact sublevel set. P-Burst tests the joint decrease for multiple blocks and keeps the current iterate if all trials fail. Each refresh assigns every singleton a fixed positive probability. For geometrically distributed burst lengths, conditioning on observed selections without revealing the remaining length gives a positive refresh probability at each step. Thus Eq. (\ref{eq:singletonprob}) holds.

\paragraph{Tensor RP.}
RP tests the joint decrease for multiple modes. For a single mode it skips the line search and uses $d_i=\eta(\|\mathrm{Gram}_i\|_F+\lambda)$ with $\eta=0.5$ on Gas Flow and $\eta=0.7$ on Flow Injection. Here $\mathrm{Gram}_i$ is the Gram matrix of the Khatri--Rao product of the other factors. The exact block curvature is $\|\mathrm{Gram}_i\|_2+\lambda$. On Gas Flow the sufficient margin condition for $\varepsilon>0$ is
\begin{equation}\label{eq:grammargin}
 d_i\geq\|\mathrm{Gram}_i\|_2+\lambda+\varepsilon
 \quad\Longleftrightarrow\quad
 \|\mathrm{Gram}_i\|_F\geq 2\|\mathrm{Gram}_i\|_2+\lambda+2\varepsilon .
\end{equation}
Tensor RP uses this inexpensive proxy without testing the margin and allows nonmonotone steps. On Gas Flow, 26 of 30 runs exhibited an increase larger than $10^{-8}$ between consecutive recorded objectives. In run 8, the objective rose from $170.242$ to $172.759$ between $2.209$ and $2.309$ seconds.

\subsection{Main wall-clock comparison across 16 methods}
\label{subsec:exp-main}

\begin{figure}[!htbp]
\centering
\includegraphics[width=\linewidth,height=.34\textheight,keepaspectratio]{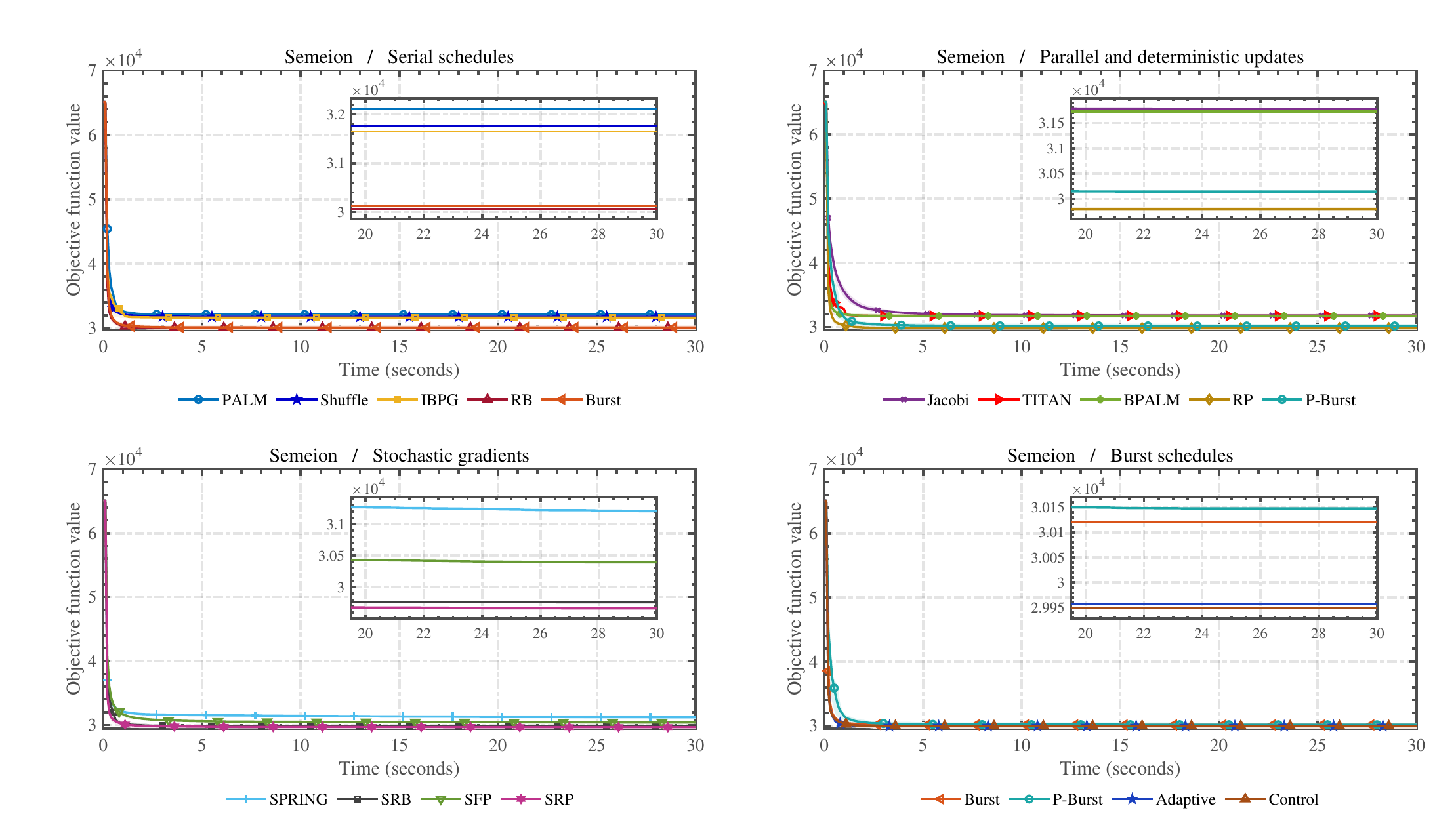}\par
\medskip
\includegraphics[width=\linewidth,height=.34\textheight,keepaspectratio]{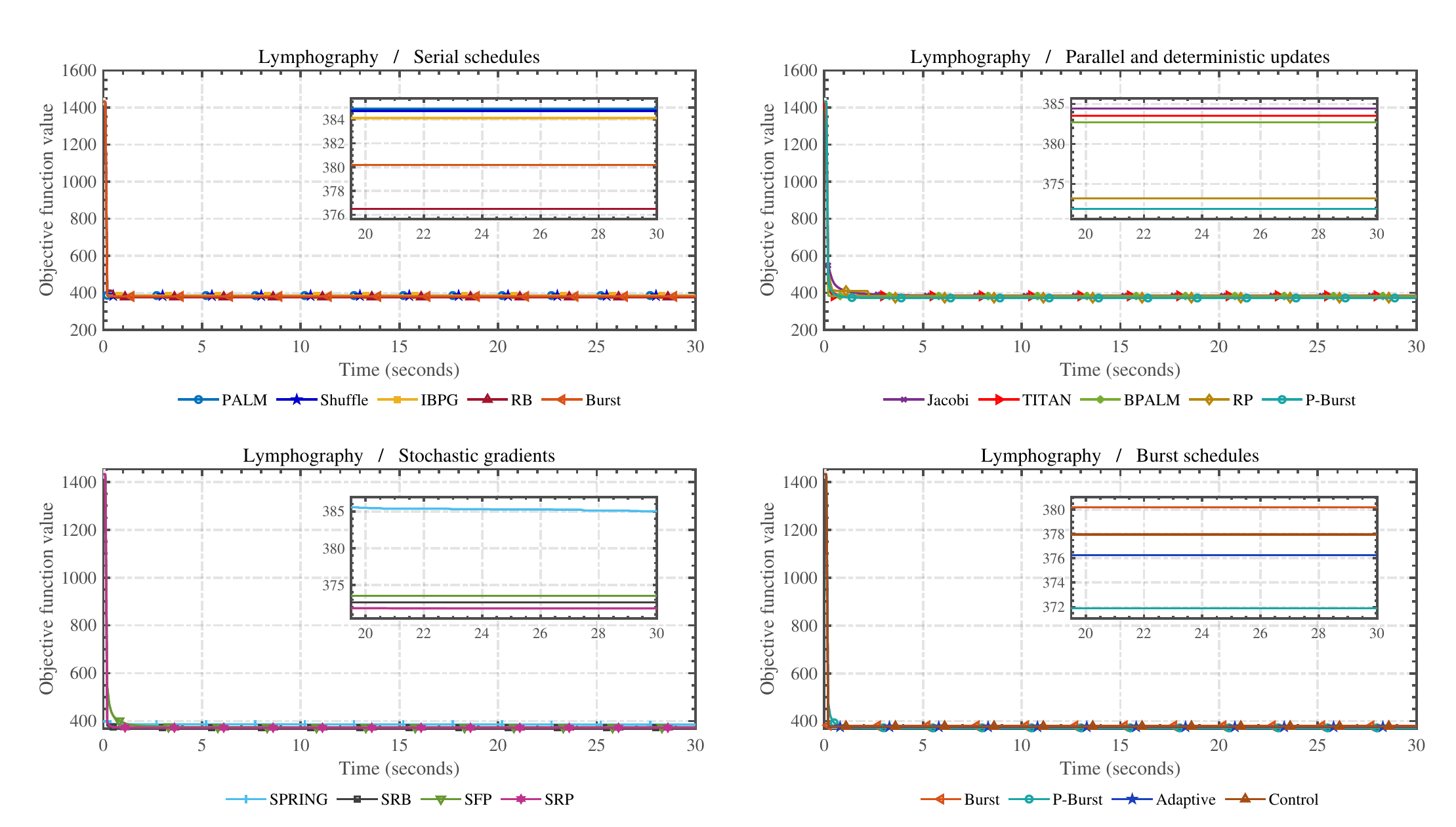}
\caption{Objective value versus wall-clock time for $\ell_0$-SNMF on Semeion (top) and Lymphography (bottom). Curves and shaded regions show means and interquartile ranges over 30 paired runs; insets enlarge the final stage.}
\label{fig:snmf}
\end{figure}

\begin{figure}[!htbp]
\centering
\includegraphics[width=\linewidth,height=.34\textheight,keepaspectratio]{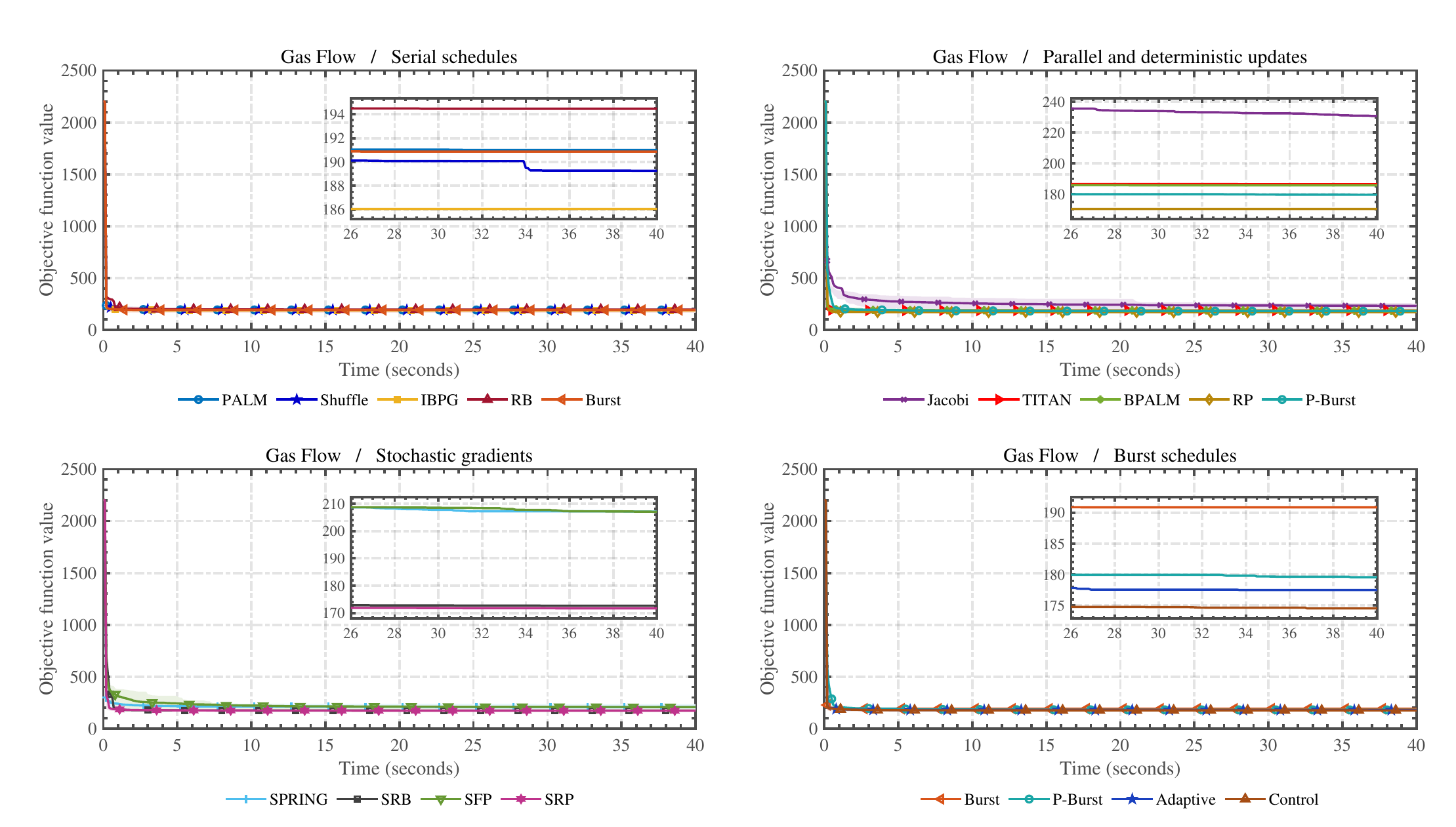}\par
\medskip
\includegraphics[width=\linewidth,height=.34\textheight,keepaspectratio]{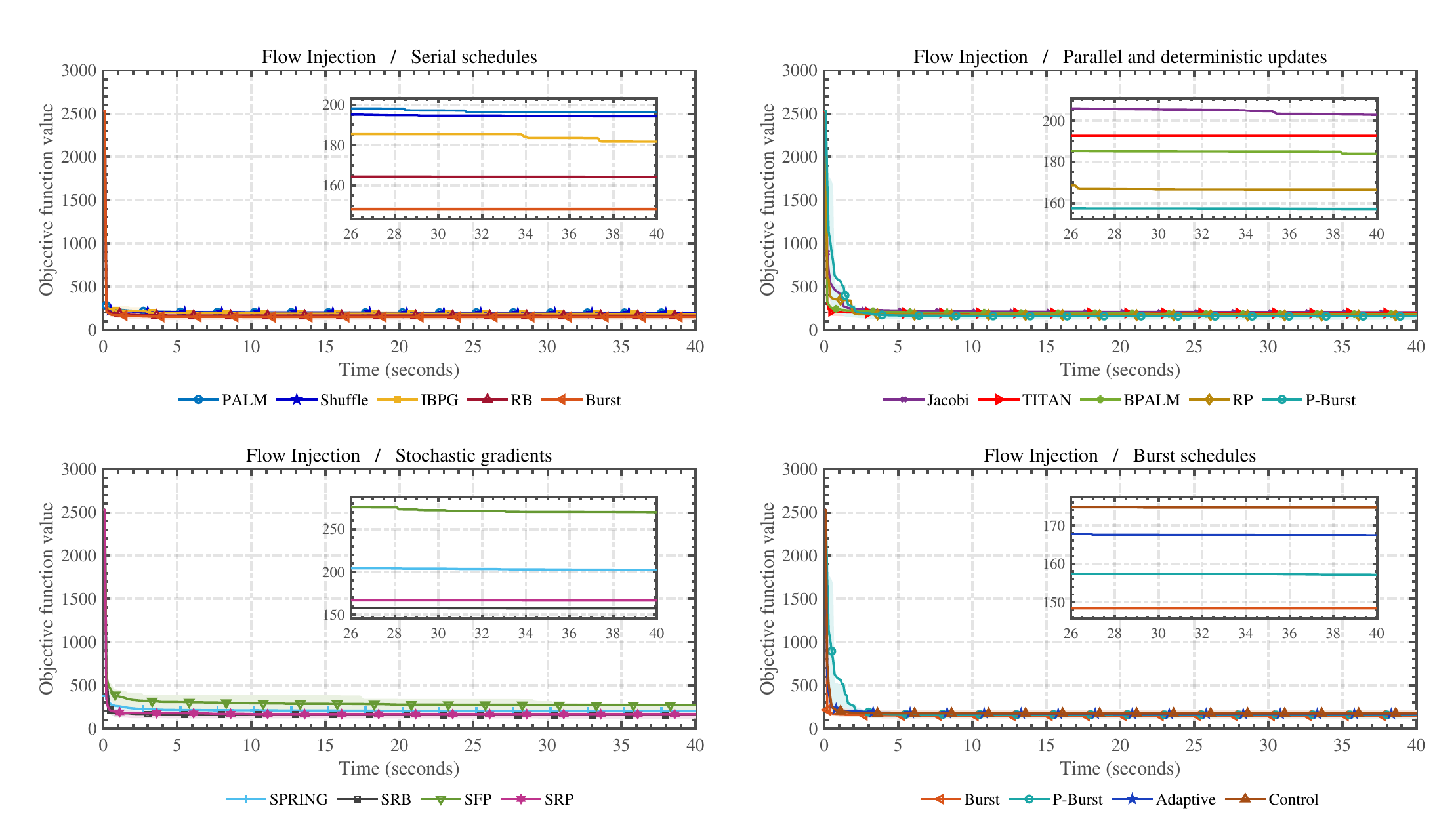}
\caption{Objective value versus wall-clock time for $\ell_0$-SNCP on Gas Flow (top) and Flow Injection (bottom). Curves and shaded regions show means and interquartile ranges over 30 paired runs; insets enlarge the final stage.}
\label{fig:sncp}
\end{figure}

Table~\ref{tab:main-exp} summarizes the strongest external baseline against the top proposed schedule on each dataset, Figures~\ref{fig:snmf} and~\ref{fig:sncp} display the convergence trajectories, and Tables~\ref{tab:sem}--\ref{tab:flow} report full statistics for all 16 methods, including relative reconstruction error ($\mathrm{Rel.}:=\frac{\|\text{residual}\|_F}{\|\text{data}\|_F}$), overall best-run counts (Wins), paired wins against the best external baseline, and two-sided Wilcoxon signed-rank $p$-values (reported descriptively with zero differences removed and average ranks for ties).

\begin{table}[!htbp]
\centering
\caption{Summary of final objective values (mean $\pm$ standard deviation) over 30 paired runs, comparing the best external baseline with the best proposed sweep-free schedule on each benchmark.}
\label{tab:main-exp}
\setlength{\tabcolsep}{4pt}
\resizebox{\linewidth}{!}{%
\begin{tabular}{@{}llrlrrr@{}}
\toprule
Data set & Baseline & Objective & Proposed & Objective & Reduction & Paired wins\\
\midrule
Semeion & SPRING & $31206.40\pm360.97$ & SRP & $29661.20\pm303.70$ & $4.95\%$ & $30/30$\\
Lymphography & BPALM & $382.71\pm5.89$ & SRP & $371.83\pm4.57$ & $2.84\%$ & $28/30$\\
Gas Flow & BPALM & $185.70\pm23.22$ & RP & $170.34\pm11.50$ & $8.27\%$ & $25/30$\\
Flow Injection & IBPG & $181.66\pm48.14$ & Burst & $148.37\pm32.20$ & $18.33\%$ & $22/30$\\
\bottomrule
\end{tabular}}
\end{table}

On every benchmark, a sweep-free schedule achieves the lowest mean objective value. On the two $\ell_0$-SNMF benchmarks (Tables~\ref{tab:sem} and~\ref{tab:lym}), SVRG-based SRP attains the lowest mean objective, reducing the best external baseline mean by $4.95\%$ over SPRING on Semeion ($30/30$ paired wins, $p=1.86\times10^{-9}$) and by $2.84\%$ over BPALM on Lymphography ($28/30$ paired wins, $p=9.31\times10^{-9}$). On Lymphography, exact-gradient P-Burst covered by Theorem~\ref{thm:exact} via Remark~\ref{rem:backtracking} reaches virtually the same mean ($371.87\pm5.10$, $29/30$ paired wins), while exact-gradient RP attains the lowest overall median ($370.44$).

On the two tensor benchmarks (Tables~\ref{tab:gas} and~\ref{tab:flow}), RP on Gas Flow and Burst on Flow Injection attain the lowest mean objectives among all 16 methods and smaller standard deviations than the leading external baselines. On Gas Flow, RP with sampling weights $(0.55,0.10,0.35)$ lowers the mean by $8.27\%$ relative to BPALM ($170.34$ versus $185.70$, $25/30$ paired wins) and reduces the standard deviation from $23.22$ to $11.50$. On Flow Injection, Burst lowers the mean by $18.33\%$ relative to IBPG ($148.37$ versus $181.66$, $22/30$ paired wins, $p=0.00299$) and reduces the standard deviation from $48.14$ to $32.20$. P-Burst attains the lowest median ($129.75$).

Across all four datasets, randomized subset updates also consistently outperform full synchronous updates: RP beats deterministic Jacobi in $30$, $25$, $29$, and $23$ of the $30$ runs on Semeion, Lymphography, Gas Flow, and Flow Injection, respectively, while both SRB and SRP attain lower mean objectives than full-parallel SFP on every dataset (winning at least $20/30$ runs with $p<0.01$ on Semeion, Gas Flow, and Flow Injection, and $16/30$ and $18/30$ runs on Lymphography). Adaptive sampling and fixed-probability Control perform comparably ($13$, $21$, $13$, and $13$ wins for Adaptive across the four datasets, with $p$-values $0.968$, $0.191$, $0.289$, and $0.777$).

\begin{table}[!htbp]\centering\small\setlength{\tabcolsep}{3pt}
\caption{Complete 30-run results on Semeion ($\ell_0$-SNMF). Paired tests compare against SPRING, the external baseline with the lowest mean. Bold marks the minimum in each objective column.}
\label{tab:sem}
\resizebox{\linewidth}{!}{%
\begin{tabular}{lrrrrrr}
\toprule
Method & Mean $\pm$ SD & Median (IQR) & Rel. $\pm$ SD & Wins & Paired wins & $p$ \\
\midrule
PALM & 32118.72 $\pm$ 385.77 & 32204.10 (419.71) & 0.6923 $\pm$ 0.0042 & 0 & 1/30 & $5.59\times 10^{-9}$ \\
Shuffle & 31753.47 $\pm$ 431.83 & 31731.11 (569.80) & 0.6884 $\pm$ 0.0047 & 0 & 5/30 & $2.08\times 10^{-5}$ \\
IBPG & 31646.01 $\pm$ 356.66 & 31632.64 (308.25) & 0.6872 $\pm$ 0.0039 & 0 & 7/30 & 0.000111 \\
Jacobi & 31777.16 $\pm$ 306.79 & 31726.21 (395.61) & 0.6886 $\pm$ 0.0033 & 0 & 2/30 & $8.01\times 10^{-8}$ \\
TITAN & 31721.45 $\pm$ 382.42 & 31768.58 (497.59) & 0.6880 $\pm$ 0.0042 & 0 & 5/30 & $9.22\times 10^{-6}$ \\
BPALM & 31722.13 $\pm$ 395.29 & 31731.31 (527.38) & 0.6880 $\pm$ 0.0043 & 0 & 3/30 & $1.4\times 10^{-5}$ \\
SPRING & 31206.40 $\pm$ 360.97 & 31222.40 (441.75) & 0.6824 $\pm$ 0.0039 & 0 & -- & -- \\
RB & 30062.09 $\pm$ 454.60 & 30034.25 (405.15) & 0.6698 $\pm$ 0.0051 & 1 & 28/30 & $1.86\times 10^{-8}$ \\
Burst & 30119.78 $\pm$ 400.68 & 30136.66 (641.88) & 0.6704 $\pm$ 0.0045 & 0 & 29/30 & $1.3\times 10^{-8}$ \\
RP & 29804.84 $\pm$ 409.44 & 29706.54 (460.71) & 0.6669 $\pm$ 0.0046 & 4 & 30/30 & $1.86\times 10^{-9}$ \\
SRB & 29759.21 $\pm$ 374.95 & 29850.12 (393.62) & 0.6664 $\pm$ 0.0042 & 7 & 30/30 & $1.86\times 10^{-9}$ \\
SFP & 30394.25 $\pm$ 246.22 & 30392.32 (380.23) & 0.6735 $\pm$ 0.0027 & 0 & 29/30 & $5.59\times 10^{-9}$ \\
SRP & \textbf{29661.20 $\pm$ 303.70} & \textbf{29615.85 (433.23)} & 0.6653 $\pm$ 0.0034 & 12 & 30/30 & $1.86\times 10^{-9}$ \\
P-Burst & 30147.64 $\pm$ 382.76 & 30145.23 (589.60) & 0.6707 $\pm$ 0.0043 & 0 & 30/30 & $1.86\times 10^{-9}$ \\
Adaptive & 29957.50 $\pm$ 356.77 & 29938.66 (597.48) & 0.6686 $\pm$ 0.0040 & 3 & 30/30 & $1.86\times 10^{-9}$ \\
Control & 29948.51 $\pm$ 397.71 & 29985.42 (616.63) & 0.6685 $\pm$ 0.0044 & 3 & 30/30 & $1.86\times 10^{-9}$ \\
\bottomrule
\end{tabular}}
\end{table}

\begin{table}[!htbp]\centering\small\setlength{\tabcolsep}{3pt}
\caption{Complete 30-run results on Lymphography ($\ell_0$-SNMF). Paired tests compare against BPALM, the external baseline with the lowest mean. Bold marks the minimum in each objective column.}
\label{tab:lym}
\resizebox{\linewidth}{!}{%
\begin{tabular}{lrrrrrr}
\toprule
Method & Mean $\pm$ SD & Median (IQR) & Rel. $\pm$ SD & Wins & Paired wins & $p$ \\
\midrule
PALM & 384.93 $\pm$ 5.98 & 384.41 (7.04) & 0.5376 $\pm$ 0.0042 & 0 & 12/30 & 0.171 \\
Shuffle & 384.73 $\pm$ 5.56 & 384.85 (6.42) & 0.5374 $\pm$ 0.0039 & 0 & 13/30 & 0.237 \\
IBPG & 384.12 $\pm$ 5.80 & 383.90 (6.86) & 0.5370 $\pm$ 0.0040 & 0 & 13/30 & 0.516 \\
Jacobi & 384.44 $\pm$ 4.55 & 383.93 (5.41) & 0.5372 $\pm$ 0.0032 & 0 & 8/30 & 0.0879 \\
TITAN & 383.55 $\pm$ 5.44 & 383.23 (9.15) & 0.5366 $\pm$ 0.0038 & 0 & 14/30 & 0.612 \\
BPALM & 382.71 $\pm$ 5.89 & 382.62 (7.79) & 0.5360 $\pm$ 0.0041 & 0 & -- & -- \\
SPRING & 385.01 $\pm$ 5.49 & 384.97 (8.52) & 0.5376 $\pm$ 0.0038 & 0 & 11/30 & 0.14 \\
RB & 376.49 $\pm$ 9.17 & 374.93 (12.80) & 0.5316 $\pm$ 0.0064 & 3 & 24/30 & 0.00158 \\
Burst & 380.20 $\pm$ 10.54 & 378.52 (13.53) & 0.5342 $\pm$ 0.0074 & 3 & 19/30 & 0.221 \\
RP & 373.21 $\pm$ 8.51 & \textbf{370.44 (5.31)} & 0.5293 $\pm$ 0.0060 & 5 & 25/30 & 0.00017 \\
SRB & 372.66 $\pm$ 5.27 & 371.69 (6.06) & 0.5289 $\pm$ 0.0037 & 3 & 27/30 & $4.42\times 10^{-6}$ \\
SFP & 373.56 $\pm$ 5.55 & 372.34 (5.00) & 0.5296 $\pm$ 0.0039 & 3 & 27/30 & $1.42\times 10^{-6}$ \\
SRP & \textbf{371.83 $\pm$ 4.57} & 370.68 (4.92) & 0.5283 $\pm$ 0.0032 & 3 & 28/30 & $9.31\times 10^{-9}$ \\
P-Burst & 371.87 $\pm$ 5.10 & 371.58 (3.33) & 0.5284 $\pm$ 0.0036 & 6 & 29/30 & $1.64\times 10^{-7}$ \\
Adaptive & 376.26 $\pm$ 7.43 & 374.88 (10.46) & 0.5315 $\pm$ 0.0052 & 3 & 21/30 & 0.00158 \\
Control & 377.96 $\pm$ 8.44 & 377.40 (13.55) & 0.5327 $\pm$ 0.0059 & 1 & 20/30 & 0.0164 \\
\bottomrule
\end{tabular}}
\end{table}

\begin{table}[!htbp]\centering\small\setlength{\tabcolsep}{3pt}
\caption{Complete 30-run results on Gas Flow ($\ell_0$-SNCP). Paired tests compare against BPALM, the external baseline with the lowest mean. Bold marks the minimum in each objective column.}
\label{tab:gas}
\resizebox{\linewidth}{!}{%
\begin{tabular}{lrrrrrr}
\toprule
Method & Mean $\pm$ SD & Median (IQR) & Rel. $\pm$ SD & Wins & Paired wins & $p$ \\
\midrule
PALM & 191.01 $\pm$ 29.12 & 178.54 (29.92) & 0.2929 $\pm$ 0.0213 & 0 & 9/30 & 0.0137 \\
Shuffle & 189.26 $\pm$ 33.76 & 175.66 (35.00) & 0.2914 $\pm$ 0.0239 & 0 & 17/30 & 1 \\
IBPG & 186.06 $\pm$ 24.82 & 173.07 (24.44) & 0.2892 $\pm$ 0.0187 & 0 & 12/30 & 0.382 \\
Jacobi & 230.74 $\pm$ 67.56 & 211.30 (73.86) & 0.3198 $\pm$ 0.0445 & 0 & 2/30 & $4.42\times 10^{-6}$ \\
TITAN & 186.46 $\pm$ 28.16 & 173.30 (23.81) & 0.2894 $\pm$ 0.0208 & 0 & 12/30 & 0.309 \\
BPALM & 185.70 $\pm$ 23.22 & 178.05 (33.85) & 0.2890 $\pm$ 0.0176 & 0 & -- & -- \\
SPRING & 207.12 $\pm$ 50.91 & 184.40 (61.82) & 0.3039 $\pm$ 0.0349 & 0 & 9/30 & 0.0473 \\
RB & 194.46 $\pm$ 46.25 & 171.26 (36.80) & 0.2946 $\pm$ 0.0319 & 1 & 17/30 & 0.968 \\
Burst & 190.87 $\pm$ 45.45 & 169.77 (20.64) & 0.2919 $\pm$ 0.0318 & 3 & 14/30 & 0.903 \\
RP & \textbf{170.34 $\pm$ 11.50} & 166.31 (4.60) & 0.2772 $\pm$ 0.0091 & 4 & 25/30 & 0.000209 \\
SRB & 172.67 $\pm$ 18.96 & 167.11 (5.92) & 0.2788 $\pm$ 0.0143 & 4 & 24/30 & 0.00348 \\
SFP & 207.05 $\pm$ 84.22 & 175.31 (16.67) & 0.3014 $\pm$ 0.0520 & 2 & 15/30 & 0.935 \\
SRP & 171.66 $\pm$ 14.69 & \textbf{165.83 (9.47)} & 0.2782 $\pm$ 0.0114 & 5 & 22/30 & 0.00578 \\
P-Burst & 179.56 $\pm$ 35.94 & 167.44 (15.05) & 0.2837 $\pm$ 0.0249 & 6 & 22/30 & 0.0234 \\
Adaptive & 177.50 $\pm$ 21.60 & 170.11 (10.64) & 0.2826 $\pm$ 0.0165 & 2 & 21/30 & 0.0636 \\
Control & 174.52 $\pm$ 18.86 & 166.80 (10.37) & 0.2803 $\pm$ 0.0145 & 3 & 23/30 & 0.00871 \\
\bottomrule
\end{tabular}}
\end{table}

\begin{table}[!htbp]\centering\small\setlength{\tabcolsep}{3pt}
\caption{Complete 30-run results on Flow Injection ($\ell_0$-SNCP). Paired tests compare against IBPG, the external baseline with the lowest mean. Bold marks the minimum in each objective column.}
\label{tab:flow}
\resizebox{\linewidth}{!}{%
\begin{tabular}{lrrrrrr}
\toprule
Method & Mean $\pm$ SD & Median (IQR) & Rel. $\pm$ SD & Wins & Paired wins & $p$ \\
\midrule
PALM & 196.18 $\pm$ 30.01 & 190.50 (26.00) & 0.2780 $\pm$ 0.0214 & 0 & 12/30 & 0.184 \\
Shuffle & 194.16 $\pm$ 29.34 & 187.38 (13.90) & 0.2766 $\pm$ 0.0201 & 0 & 12/30 & 0.1 \\
IBPG & 181.66 $\pm$ 48.14 & 188.56 (47.50) & 0.2660 $\pm$ 0.0353 & 2 & -- & -- \\
Jacobi & 202.86 $\pm$ 35.46 & 194.21 (27.43) & 0.2824 $\pm$ 0.0244 & 1 & 12/30 & 0.0919 \\
TITAN & 192.67 $\pm$ 56.52 & 189.75 (70.03) & 0.2734 $\pm$ 0.0398 & 1 & 12/30 & 0.146 \\
BPALM & 184.02 $\pm$ 44.59 & 183.56 (33.61) & 0.2680 $\pm$ 0.0328 & 1 & 12/30 & 0.416 \\
SPRING & 202.20 $\pm$ 22.97 & 196.91 (24.79) & 0.2826 $\pm$ 0.0158 & 0 & 12/30 & 0.0345 \\
RB & 164.20 $\pm$ 35.50 & 182.47 (60.94) & 0.2535 $\pm$ 0.0285 & 2 & 19/30 & 0.0879 \\
Burst & \textbf{148.37 $\pm$ 32.20} & 145.58 (65.09) & 0.2410 $\pm$ 0.0264 & 4 & 22/30 & 0.00299 \\
RP & 166.52 $\pm$ 37.47 & 182.06 (66.55) & 0.2551 $\pm$ 0.0299 & 1 & 18/30 & 0.253 \\
SRB & 157.17 $\pm$ 41.20 & 166.15 (69.18) & 0.2474 $\pm$ 0.0327 & 7 & 20/30 & 0.0384 \\
SFP & 269.91 $\pm$ 116.41 & 225.18 (91.44) & 0.3209 $\pm$ 0.0636 & 0 & 8/30 & $2.08\times 10^{-5}$ \\
SRP & 166.44 $\pm$ 52.03 & 178.94 (68.49) & 0.2539 $\pm$ 0.0387 & 4 & 21/30 & 0.152 \\
P-Burst & 157.14 $\pm$ 52.56 & \textbf{129.75 (75.40)} & 0.2465 $\pm$ 0.0394 & 3 & 20/30 & 0.0606 \\
Adaptive & 167.41 $\pm$ 43.87 & 167.12 (58.79) & 0.2554 $\pm$ 0.0335 & 3 & 15/30 & 0.503 \\
Control & 174.59 $\pm$ 64.99 & 161.13 (86.70) & 0.2593 $\pm$ 0.0445 & 1 & 17/30 & 0.543 \\
\bottomrule
\end{tabular}}
\end{table}

\subsection{Matched-stepsize ablation on pure block selection}
\label{subsec:ablation}

Because the main benchmark reflects the joint impact of sweep-free scheduling, stepsize selection, and intermediate contraction caching, we next isolate pure block-selection order over ten fresh initializations per dataset under identical time budgets ($30$~s for matrices, $40$~s for tensors). All four schedules in Table~\ref{tab:ablation} use the exact same spectral curvature estimate multiplied by $0.2$ as the initial stepsize denominator, at most $20$ backtracking doublings, and a sufficient decrease constant of $10^{-12}$, without burst caching or unequal mode weights. Cyclic updates blocks in a fixed deterministic sweep; Shuffle draws a fresh random permutation per sweep; Uniform RB samples one block uniformly with replacement; and Uniform RP includes each block independently with probability $\frac{1}{2}$ (drawing one block uniformly if empty) and evaluates gradients jointly at the current point.

\begin{table}[!htbp]\centering\small
\caption{Matched-stepsize scheduling ablation over ten fresh starts. Paired wins and two-sided Wilcoxon signed-rank tests compare each randomized rule against deterministic Cyclic updates.}
\label{tab:ablation}
\resizebox{\linewidth}{!}{%
\begin{tabular}{llrrrr}\toprule
Dataset & Schedule & Mean $\pm$ SD & Median (IQR) & Wins & $p$ \\ \midrule
Semeion & Cyclic & 29951.401 $\pm$ 176.369 & 29983.774 (129.243) & -- & -- \\
Semeion & Shuffle & 29897.213 $\pm$ 356.080 & 29852.449 (396.859) & 5/10 & 0.695 \\
Semeion & Uniform RB & 29825.911 $\pm$ 406.393 & 29835.996 (399.362) & 7/10 & 0.375 \\
Semeion & Uniform RP & 29964.137 $\pm$ 408.218 & 30050.346 (625.513) & 4/10 & 0.922 \\
Lymphography & Cyclic & 371.824 $\pm$ 3.910 & 372.207 (6.437) & -- & -- \\
Lymphography & Shuffle & 375.606 $\pm$ 5.135 & 374.764 (7.349) & 3/10 & 0.0645 \\
Lymphography & Uniform RB & 373.879 $\pm$ 6.651 & 374.236 (10.649) & 4/10 & 0.432 \\
Lymphography & Uniform RP & 372.613 $\pm$ 7.687 & 369.987 (6.544) & 6/10 & 0.922 \\
Gas Flow & Cyclic & 174.847 $\pm$ 15.683 & 168.073 (8.903) & -- & -- \\
Gas Flow & Shuffle & 179.679 $\pm$ 28.814 & 170.403 (12.278) & 6/10 & 0.846 \\
Gas Flow & Uniform RB & 184.213 $\pm$ 31.412 & 169.754 (11.439) & 6/10 & 1 \\
Gas Flow & Uniform RP & 236.415 $\pm$ 92.578 & 203.977 (71.245) & 3/10 & 0.0273 \\
Flow Injection & Cyclic & 198.182 $\pm$ 81.126 & 189.143 (107.205) & -- & -- \\
Flow Injection & Shuffle & 180.190 $\pm$ 30.600 & 187.745 (11.676) & 5/10 & 0.695 \\
Flow Injection & Uniform RB & 193.087 $\pm$ 70.305 & 181.671 (104.054) & 5/10 & 0.922 \\
Flow Injection & Uniform RP & 215.976 $\pm$ 55.652 & 218.568 (45.120) & 3/10 & 0.492 \\
\bottomrule\end{tabular}}\end{table}

Table~\ref{tab:ablation} shows that Uniform RB slightly lowers the mean objective relative to Cyclic on Semeion and Flow Injection. On Gas Flow, Uniform RP evaluates several blocks jointly and completes $5{,}987.8$ effective updates on average in $40$ seconds, compared with $21{,}733.5$ for Cyclic. Its mean objective is higher ($236.415$ versus $174.847$, $p=0.0273$). On Gas Flow, the probability of selecting multiple modes is $2.91\%$ for RP and $50\%$ for Uniform RP. In the main comparison, RP uses mode weights $(0.55,0.10,0.35)$ and the singleton step described in Eq. (\ref{eq:grammargin}) and attains the lowest mean objective of $170.34$ in Table~\ref{tab:gas}. A fixed window can accommodate unequal mode frequencies. Removing the window allows a block or a proper subset to remain active for arbitrarily long bursts, so that products of the fixed factors can be reused throughout each burst. It also permits dynamic subset selection without prescribing a deadline for visiting every block.

\subsection{Block-activation waits beyond bounded sweep windows}
\label{subsec:mechanism}

Finally, to verify trajectory behavior across long single-factor absences, we tracked $1{,}024$ exact-gradient updates on Lymphography ($148$ samples, $r=8$) from a shared initialization generated by projecting independent $\mathrm{Unif}[0,1]$ entries onto the $30\%$-sparse nonnegative set (NumPy PCG64, seed 20261216). Each step used a scalar proximal metric equal to $1.05$ times the exact block Lipschitz constant (including the $\lambda$ regularizer) under three rules: deterministic alternating bursts of four updates per factor, Sticky Random Burst ($\gamma=0.2$, $p_1=p_2=0.5$), and greedy largest-virtual-residual selection.

\begin{figure}[!htbp]
\centering
\includegraphics[width=\linewidth]{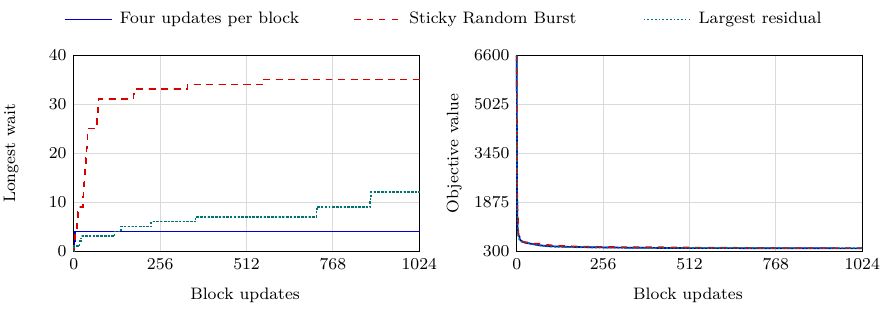}
\caption{Maximum consecutive absence of either factor (left) and objective value (right) over $1{,}024$ exact-gradient updates on Lymphography.}
\label{fig:mechanism}
\end{figure}

As shown in Figure~\ref{fig:mechanism}, the maximum observed consecutive waits without updating a factor were $4$, $35$, and $12$ steps for alternating four-step bursts, Sticky Random Burst, and largest-residual selection, respectively, reaching comparable terminal objectives of $385.76$, $390.24$, and $393.03$ (for the sticky chain, any block of $q$ steps retains the current factor without refresh with probability $0.8^q$). The objective decreases monotonically along the recorded sticky trajectory, including a wait of 35 updates compared with the four-update bound of the alternating rule.

\section{Conclusion}
\label{sec:conclusion}

We have shown that mandatory block sweeps---long treated as indispensable for whole-sequence K{\L} convergence in nonconvex and nonsmooth block proximal linearization---are unnecessary. By pairing an exact pathwise finite-or-recurrent residual characterization on $\Omega_{\mathrm{FR}}$ with a virtual-point regularized K{\L} estimate and a conditional Borel--Cantelli summability transfer, we established almost-sure finite trajectory length for exact-gradient randomized single-block, unbounded sticky-burst, and joint-majorized parallel-subset updates without assuming isolated cluster points, global gradient smoothness, or deterministic limiting objective values. Unifying memory-based stochastic estimators through an augmented K{\L} potential and applying Egorov's theorem with dominated convergence further yielded whole-sequence almost-uniform, strong $L^p$, and finite-order Wasserstein convergence to a measurable critical random limit. Our schedules attain the lowest mean objective values on all four benchmarks under the prescribed time budgets. The matched-stepsize comparison on Gas Flow shows the per-step overhead of frequent uniform multi-mode updates without unequal mode weighting, whereas burst schedules amortize fixed-factor contractions across arbitrarily long runs. Two directions for future work are to extend the sweep-free K{\L} analysis to controlled nonmonotone singleton steps and to construct explicit multiblock potentials for SVRG and SARAH under nonconvex $\ell_0$ constraints.

\bibliographystyle{abbrvnat}
\bibliography{refer}
\end{document}